\documentclass[11pt,a4paper]{article}

\usepackage[utf8]{inputenc}
\usepackage[T1]{fontenc}
\usepackage{lmodern}
\usepackage{amsmath,amssymb,amsthm,amsfonts,mathtools}
\usepackage{mathrsfs}
\usepackage{bm}
\usepackage{enumitem}
\usepackage{geometry}
\usepackage{setspace}
\usepackage{hyperref}
\hypersetup{hidelinks}
\usepackage{graphicx, float}
\graphicspath{{figures/}}
\usepackage{booktabs}
\usepackage{array}
\usepackage{multirow}
\usepackage{cite}
\usepackage{color}
\usepackage{url}
\usepackage{tikz}
\usetikzlibrary{arrows.meta,positioning,calc,decorations.pathreplacing}

\numberwithin{equation}{section}

\newtheorem{theorem}{Theorem}[section]
\newtheorem{proposition}[theorem]{Proposition}
\newtheorem{lemma}[theorem]{Lemma}
\newtheorem{corollary}[theorem]{Corollary}
\theoremstyle{definition}
\newtheorem{definition}[theorem]{Definition}
\newtheorem{remark}[theorem]{Remark}
\newtheorem{assumption}[theorem]{Assumption}

\title{Bifurcation thresholds and boundary exchange in a parabolic $p$-Laplacian taxis system}
\author{Marcial Nguemfouo\thanks{Corresponding author. Department of Mathematics and Applied Mathematics, North-West University, Potchefstroom, South Africa; Department of Mathematics, Faculty of Science, University of Yaound\'e I, Cameroon. E-mail: \texttt{57725217@mynwu.ac.za}; \texttt{marcial.nguemfouo@facsciences-uy1.cm}. ORCID: 0009-0007-2885-9326.}}
\date{}

\begin{document}
\maketitle

\begin{abstract}
We study the onset of patterns and the response to nonlinear boundary
exchange in a parabolic taxis system with $p$-Laplacian diffusion. At zero
boundary exchange, we derive the critical taxis strength for each positive
Neumann mode and identify the first spectral crossing on a bounded domain.
For $p>3$, a simple, nonresonant crossing yields a local branch of
nonconstant steady states. Away from the crossings, we continue the positive
equilibrium in the boundary exchange parameter and compute the derivative of
the total stationary mass at zero exchange. This derivative is positive
for every nonnegative, nontrivial boundary weight. Centered differences
on four successively refined meshes verify the stationary sensitivity formula.
Finite-element
continuation on an ellipse tracks the selected branch on three meshes, and
all 30 sampled states have negative discrete spectral abscissa. Transient
ellipsoid simulations show that stronger boundary exchange increases the
mass at the final time while the pointwise density response changes sign.
For positive boundary sources with $1<q\le2$ and $p>4$, we derive coupled
mass and energy estimates without smallness assumptions on the taxis or
exchange parameters. A Rothe scheme yields a conditional criterion for
global weak solvability.
\end{abstract}



\section{Introduction}

Two parameters govern the response of the system studied here. With zero boundary exchange, varying the taxis strength can destabilize a homogeneous equilibrium at a spatial frequency selected by the domain. Away from this threshold, varying the boundary flux instead changes the mass of the nearby stationary state. We derive the spectral threshold and the stationary mass response to boundary exchange. Finite-element continuation resolves the bifurcating branch, and transient simulations examine the mass response at finite time. In the vascularized stage of tumor development, the secretion of angiogenic factors induces capillary migration toward the tumor and contributes to the formation of a vascular network that supports growth and invasion. This biological picture has led to a broad family of angiogenesis and chemotaxis--haptotaxis systems; see, for instance, the models of Levine and Sleeman, Chaplain, Levine--Sleeman--Hamilton, and Anderson--Chaplain \cite{LevineSleeman1997,Chaplain1996,LevineSleemanHamilton2001,AndersonChaplain1998}. In parallel, the mathematical study of chemotaxis systems with nonlinear diffusion has shown that \(p\)-Laplacian regularization may strongly influence global existence, boundedness, and stabilization properties \cite{CorriasPerthameZaag2004,LankeitWang2017,LiuLi2020,DaiLiu2022}.

A particularly relevant recent contribution is the work of Liu and Zhou \cite{LiuZhou2026}, who established global strong solvability for the angiogenesis system
\begin{equation}
	\label{eq:LZmodel-paper1}
	\begin{cases}
		u_t = \nabla\cdot\big((|\nabla u|^{p-2}+\delta)\nabla u\big)-\chi\nabla\cdot(u\nabla v),\\[1mm]
		v_t = -uv,
	\end{cases}
\end{equation}
under homogeneous Neumann boundary conditions and under the critical exponent restriction
\begin{equation}
	\label{eq:LZcritical-paper1}
	p > p_s := \max\left\{2,\frac{1+\sqrt{1+4N}}{2}\right\}.
\end{equation}
Their analysis highlights a central difficulty of the source system: the absence of diffusion in the \(v\)-equation forces one to combine entropy estimates, Moser iteration, and nonlinear diffusion arguments in a delicate way.

The present paper is intended to build a bridge between this parabolic \(p\)-Laplacian angiogenesis framework and the theory of nonlinear Neumann boundary conditions for \(p\)-Laplacian problems. In particular, nonlinear boundary flux laws of the form considered here are closely related to the bifurcation setting studied by Cuesta, Leadi, and Nshimirimana \cite{Cuesta2019}, as well as to the finite element bifurcation analysis developed in our earlier work \cite{NguemfouoNshimirimana2026}. These results show that nonlinear boundary effects are not merely technical: they may generate a genuine stationary structure driven by the boundary parameter.

Motivated by these two directions, we study the extended parabolic system
\begin{equation}
	\label{eq:main}
	\begin{cases}
		u_t - \nabla\!\cdot\!\left((|\nabla u|^{p-2}+\delta)\nabla u\right) + \chi \nabla\!\cdot(u\nabla v)
		= \mu u(1-u) - \alpha uv
		& \text{in } \Omega \times (0,T),\\[1mm]
		v_t - \varepsilon \Delta v = -uv + \sigma u - \beta v
		& \text{in } \Omega \times (0,T),\\[1mm]
		\left((|\nabla u|^{p-2}+\delta)\nabla u - \chi u \nabla v\right)\!\cdot \nu
		= \lambda b(x)|u|^{q-2}u
		& \text{on } \partial\Omega \times (0,T),\\[1mm]
		\partial_\nu v = 0
		& \text{on } \partial\Omega \times (0,T),\\[1mm]
		u(\cdot,0)=u_0,\qquad v(\cdot,0)=v_0
		& \text{in } \Omega,
	\end{cases}
\end{equation}
{
where $\Omega\subset\mathbb R^N$ is a smooth bounded domain, $p>1$, $\delta>0$,
$\chi,\mu,\alpha,\sigma,\beta,\varepsilon\ge0$, $\lambda\in\mathbb R$, and
$b\ge0$ is a prescribed boundary weight. We use \eqref{eq:main} as a generic
boundary-driven taxis--diffusion model motivated by active tissue interfaces.
The variable $u$ denotes a motile cell density and $v$ an effective environmental
field that biases the motion of $u$. The term $\mu u(1-u)$ represents logistic
growth and crowding, $-\alpha uv$ an adverse cell--environment interaction,
$\sigma u$ production of the environmental field by the cell population,
$-uv$ consumption or depletion of that field, and $-\beta v$ natural decay.
This interpretation is deliberately phenomenological: no claim is made that
$v$ is a single biochemical species or that the power-law boundary exchange is
microscopically derived.

The nonlinear boundary law is the distinctive analytical ingredient. The sign
of $\lambda$ separates absorption ($\lambda<0$), homogeneous exchange
($\lambda=0$), and a genuine boundary source ($\lambda>0$). Flux-at-the-interface
conditions occur in angiogenesis and chemotaxis models
\cite{DelgadoGayte2010,CieslakMorales2013,LiTao2021,AlvarezBrandleEncinas2025},
but the present problem couples such an exchange law to a $p$-Laplacian cell
equation and a parabolically regularized taxis field. The goal is to determine
when the boundary source can be controlled globally and how it changes the
stationary solution set.

The diffusion $\varepsilon\Delta v$ gives the $H^2$ dissipation used to control
the taxis contribution through
\[
\int_\Omega u\nabla v\cdot\nabla u
=-\frac12\int_\Omega u^2\Delta v,
\]
while the production/decay terms generate a positive homogeneous stationary
state. Relative to the parabolic--ODE model of Liu and Zhou
\cite{LiuZhou2026}, the present system therefore addresses a different
question: nonlinear boundary exchange in a genuinely parabolic taxis system.
}

{\subsection*{Main results}

The paper has three principal analytical contributions.

\medskip
\noindent\textbf{(I) Positive-state stationary branches and bifurcation.}
At $\lambda=0$ the system has an explicit positive homogeneous equilibrium
$(u_*,v_*)$. In a $W^{2,r}$ setting, $r>N$, the stationary operator is continuously differentiable for $p>3$
near this state for every $q>1$. The modal determinant is
\[
D_\chi(k)=\delta k+\mu u_*+\frac{(\alpha u_*-\chi u_*k)(\sigma-v_*)}{\varepsilon k+u_*+\beta}.
\]
If $D_\chi(k_j)\ne0$ on the Neumann spectrum, the implicit function theorem
gives a unique local branch $\lambda\mapsto(u_\lambda,v_\lambda)$. For a
simple positive Neumann eigenvalue $k_j$ we identify
\[
\chi_j=\frac{(\delta k_j+\mu u_*)(\varepsilon k_j+u_*+\beta)+\alpha u_*(\sigma-v_*)}{u_*k_j(\sigma-v_*)},
\]
and prove a Crandall--Rabinowitz bifurcation at $\chi=\chi_j$ under a
nonresonance condition.

\medskip
\noindent\textbf{(II) Mass and energy estimates with a positive nonlinear boundary source.}
Let
\[
p_N:=\max\left\{N,\frac{4N}{N+1}\right\}.
\]
For $\lambda\le0$ we derive estimates consistent with a conditional existence argument under $p>p_N$, subject to the compactness hypotheses below.
More importantly, for
\[
\lambda>0,\qquad 1<q\le2,\qquad p>4,
\]
we obtain a closed continuous mass--energy estimate without a smallness condition on finite $\lambda$ or $\chi$. A global weak solution follows from the conditional compactness criterion stated below only when its approximation hypotheses are verified. If
\[
M(t)=\int_\Omega u(x,t)\,dx,\qquad A(t)=\int_0^t\|\nabla u(s)\|_{L^p}^p\,ds,
\]
then
\[
\sup_{s\le t}M(s)\le C_T(1+A(t)^{1/p}).
\]
The $L^1$-based Gagliardo--Nirenberg estimate produces
\[
\rho=\frac{Np-4N+4p}{Np-4N+p},
\]
and $p>4$ implies $\rho<p$, so $A^{\rho/p}$ and $A^{4/p}$ are absorbable.

\medskip
\noindent\textbf{(III) A Rothe approximation and a conditional limit criterion.}
At each fixed time step we solve the truncated system in the full Sobolev spaces by a pseudomonotone-operator argument, thereby permitting legitimate negative-part tests. Uniform passage to the limit still requires the separate hypotheses stated in Proposition~\ref{prop:conditional-minty}. The exact discrete $v$-solution belongs to $H^2(\Omega)$ by
Neumann elliptic regularity, and time compactness uses the discrete
Aubin--Lions theorem of Dreher and J\"ungel \cite{DreherJungel2012}.

Section~\ref{sec:functional} introduces the model and weak formulation. Section~\ref{sec:stationary} gives the stationary analysis and compares its predictions with numerical continuation. Section~\ref{sec:apriori} derives the transient estimates and states the conditional existence criterion. Sections~\ref{sec:numerics} and~\ref{sec:numerics-supplement} report boundary-exchange experiments and three-dimensional refinement studies.
}

\section{Model, hypotheses and weak formulation}

\label{sec:functional}

Let $X=W^{1,p}(\Omega)$, $Y=H^1(\Omega)$ and $p'=p/(p-1)$.

\begin{assumption}[Basic data]\label{ass:main}
The domain $\Omega\subset\mathbb R^N$, $1\le N\le3$, has $C^2$ boundary.
We assume $\delta,\varepsilon>0$, $\chi,\mu,\alpha,\sigma,\beta\ge0$,
$\lambda\in\mathbb R$, $b\in L^\infty(\partial\Omega)$ with $b\ge0$, and
$1<q\le p$. The initial data satisfy
\[
u_0\in L^2(\Omega),\quad u_0\ge0,\qquad
v_0\in H^1(\Omega)\cap L^\infty(\Omega),\quad v_0\ge0.
\]
\end{assumption}

\begin{definition}\label{def:weak-solution}
A pair $(u,v)$ is a global weak solution of \eqref{eq:main} on $(0,T)$ if
\[
u\in L^p(0,T;X)\cap L^\infty(0,T;L^2),\qquad
v\in L^\infty(0,T;H^1)\cap L^2(0,T;H^2),
\]
\[
u_t\in L^{p'}(0,T;X'),\qquad v_t\in L^2(0,T;L^2),
\]
and, for all $\varphi\in X$, $\psi\in Y$,
\begin{align}
\label{eq:weak-u}
\langle u_t,\varphi\rangle
&+\int_\Omega (|\nabla u|^{p-2}+\delta)\nabla u\cdot\nabla\varphi
-\chi\int_\Omega u\nabla v\cdot\nabla\varphi \\
&=\int_\Omega(\mu u(1-u)-\alpha uv)\varphi
+\lambda\int_{\partial\Omega}b\,u^{q-1}\varphi,
\end{align}
\begin{equation}\label{eq:weak-v}
\langle v_t,\psi\rangle+\varepsilon\int_\Omega\nabla v\cdot\nabla\psi
=\int_\Omega(-uv+\sigma u-\beta v)\psi.
\end{equation}
Moreover $u,v\in C([0,T];L^2(\Omega))$ and the initial data are attained
strongly in $L^2$.
\end{definition}

\begin{lemma}[Trace absorption]\label{lem:boundary-absorption}
Assume $p>N$. For every $\eta>0$,
\[
\|w\|_{L^q(\partial\Omega)}^q\le \eta\|\nabla w\|_{L^p}^p+C_\eta(1+\|w\|_{L^2}^p),\quad 2<q\le p,
\]
and
\begin{equation}\label{eq:trace-young-sharp-2}
\|w\|_{L^q(\partial\Omega)}^q\le \eta\|\nabla w\|_{L^p}^p+C_\eta(1+\|w\|_{L^2}^2),\quad 1<q\le2.
\end{equation}
\end{lemma}

\begin{proof}
Compactness of the trace and Ehrling's lemma give
\[
\|w\|_{L^q(\partial\Omega)}\le \rho\|w\|_{W^{1,p}}+K_\rho\|w\|_{L^2}.
\]
The estimate follows from
$\|w\|_{L^p}\le C(\|\nabla w\|_{L^p}+\|w\|_{L^2})$ and Young's inequality.
The small parameter $\rho$ and the large constant $K_\rho$ are kept distinct.
\end{proof}

\begin{lemma}[Monotonicity]\label{lem:monotonicity}
For $p\ge2$,
\[
[(|\xi|^{p-2}+\delta)\xi-(|\zeta|^{p-2}+\delta)\zeta]\cdot(\xi-\zeta)
\ge c_p|\xi-\zeta|^p+\delta|\xi-\zeta|^2.
\]
For $a_{p,\kappa}(\xi)=((|\xi|^2+\kappa^2)^{(p-2)/2}+\delta)\xi$,
\[
(a_{p,\kappa}(\xi)-a_{p,\kappa}(\zeta))\cdot(\xi-\zeta)\ge\delta|\xi-\zeta|^2.
\]
\end{lemma}

\section{Stationary states, bifurcation and spectral analysis}

\label{sec:stationary}

The stationary system is
\begin{equation}\label{eq:stationary}
\begin{cases}
-\nabla\cdot((|\nabla u|^{p-2}+\delta)\nabla u)+\chi\nabla\cdot(u\nabla v)=\mu u(1-u)-\alpha uv,\\
-\varepsilon\Delta v=-uv+\sigma u-\beta v,\\
((|\nabla u|^{p-2}+\delta)\nabla u-\chi u\nabla v)\cdot\nu=\lambda b(x)u^{q-1},\\
\partial_\nu v=0.
\end{cases}
\end{equation}

\begin{proposition}[Stationary solution operator]\label{prop:solution-operator}
Assume $\beta>0$. For every nonnegative $u\in L^\infty(\Omega)$,
\[
-\varepsilon\Delta v+(u+\beta)v=\sigma u,\qquad \partial_\nu v=0,
\]
has a unique solution $v=\mathcal S(u)$ with $0\le\mathcal S(u)\le\sigma$.
If $u\in W^{1,r}$ and $r>N$, then $\mathcal S(u)\in W^{2,r}$.
\end{proposition}

\begin{theorem}[Positive homogeneous equilibrium at $\lambda=0$]\label{thm:stationary-existence}
Assume $\mu,\beta,\sigma>0$. At $\lambda=0$ there is a unique positive
spatially homogeneous equilibrium $(u_*,v_*)$, where
\[
v_*=\frac{\sigma u_*}{u_*+\beta},
\]
and $u_*$ is the unique positive root of
\[
\mu(1-u)(u+\beta)-\alpha\sigma u=0.
\]
Moreover $\mu(1-u_*)=\alpha v_*$.
\end{theorem}

\par\medskip\noindent\textbf{Fredholm setting and modal determinant.}\quad 

Fix $r>N$ and assume $\Omega\in C^{2,\gamma}$ and
$b\in W^{1-1/r,r}(\partial\Omega)$. Set
\[
\mathcal X=W^{2,r}(\Omega)^2,\qquad
\mathcal Y=L^r(\Omega)^2\times W^{1-1/r,r}(\partial\Omega)^2.
\]
Near $(u_*,v_*)$ the stationary residual is $C^1$ for $p>3$; the standard $C^2$
argument is available for $p>4$ and for the polynomial case $p=4$. Since $u_*>0$, $u^{q-1}$ is smooth for every $q>1$.

Put $d_*=u_*+\beta$ and $c_*=\sigma-v_*>0$. Since
$\mu(1-u_*)=\alpha v_*$, the linearization at $\lambda=0$ is
\[
\begin{cases}
-\delta\Delta\phi+\chi u_*\Delta\psi+\mu u_*\phi+\alpha u_*\psi=F,\\
-\varepsilon\Delta\psi-c_*\phi+d_*\psi=G,\\
\delta\partial_\nu\phi-\chi u_*\partial_\nu\psi=H,\\
\partial_\nu\psi=K.
\end{cases}
\]
If $\{k_j\}_{j\ge0}$ is the Neumann spectrum, define
\begin{equation}\label{eq:Dchi}
D_\chi(k)=\delta k+\mu u_*+\frac{(\alpha u_*-\chi u_*k)c_*}{\varepsilon k+d_*}.
\end{equation}

\begin{lemma}[Invertibility criterion]\label{lem:positive-linearization}
The linearized operator $\mathcal X\to\mathcal Y$ is an isomorphism if
$D_\chi(k_j)\ne0$ for every $j$.
\end{lemma}

\begin{proof}
For homogeneous boundary data both components satisfy Neumann conditions.
On a Neumann mode the coefficient matrix is
\[
\begin{pmatrix}
\delta k_j+\mu u_* & \alpha u_*-\chi u_*k_j\\
-c_* & \varepsilon k_j+d_*
\end{pmatrix},
\]
whose determinant is $(\varepsilon k_j+d_*)D_\chi(k_j)$. The Fredholm index-zero assertion is justified by the triangular
reference operator and compact perturbation described in
Section~\ref{sec:r29-stationary}; trivial kernel then implies invertibility.
\end{proof}

\begin{theorem}[Local continuation in the boundary parameter]\label{thm:lambda-branch}
Assume $p>3$, $q>1$, and $D_\chi(k_j)\ne0$ for all $j$. Then there are
$\lambda_0>0$ and a unique $C^1$ branch
\[
(-\lambda_0,\lambda_0)\ni\lambda\mapsto(u_\lambda,v_\lambda)\in\mathcal X
\]
of stationary solutions with $(u_0,v_0)=(u_*,v_*)$. The branch is strictly
positive for $|\lambda|$ small.
\end{theorem}

\par\medskip\noindent\textbf{Explicit threshold and Crandall--Rabinowitz bifurcation.}\quad 

For $k>0$ define
\begin{equation}\label{eq:chi-k}
\chi(k)=\frac{(\delta k+\mu u_*)(\varepsilon k+d_*)+\alpha u_*c_*}{u_*kc_*}.
\end{equation}
Let $C_*=\mu u_*d_*+\alpha u_*c_*$. Then
\begin{equation}\label{eq:chi-critical}
\chi_c=\inf_{k>0}\chi(k)=\frac{\delta d_*+\varepsilon\mu u_*+2\sqrt{\delta\varepsilon C_*}}{u_*c_*}.
\end{equation}

\begin{corollary}\label{cor:chi-critical}
If $0\le\chi<\chi_c$, then $D_\chi(k)>0$ for all $k\ge0$ and
Theorem~\ref{thm:lambda-branch} applies on every smooth bounded domain.
\end{corollary}

\begin{theorem}[Bifurcation from a positive Neumann mode]\label{thm:positive-bifurcation}
Assume $p>3$, $q>1$. Let $k_j>0$ be a simple Neumann eigenvalue and set
\[
\chi_j=\frac{(\delta k_j+\mu u_*)(\varepsilon k_j+d_*)+\alpha u_*c_*}{u_*k_jc_*}.
\]
Assume $D_{\chi_j}(k_\ell)\ne0$ for every $k_\ell\ne k_j$. Then, with
$\lambda=0$, $(u_*,v_*,\chi_j)$ is a Crandall--Rabinowitz bifurcation point.
There is a $C^1$ curve of nonconstant stationary solutions with
\[
u(s)=u_*+s\phi_j+o(s),
\]
\[
v(s)=v_*+s\frac{c_*}{\varepsilon k_j+d_*}\phi_j+o(s),
\]
where $\phi_j$ is the normalized Neumann eigenfunction associated with $k_j$.
The solutions remain positive for $|s|$ small.
\end{theorem}

\begin{proof}
At $\chi=\chi_j$ the kernel is generated by
\[
\left(\phi_j,\frac{c_*}{\varepsilon k_j+d_*}\phi_j\right).
\]
The nonresonance assumption gives codimension-one range, and
\[
\partial_\chi D_\chi(k_j)=-\frac{u_*k_jc_*}{\varepsilon k_j+d_*}\ne0.
\]
This is the transversality condition. For $p>3$, the divided-equation argument in Section~\ref{sec:r29-stationary}
provides a $C^1$ local branch without asserting $C^2$ regularity of the
undivided residual. The classical theorem is cited for context
\cite{CrandallRabinowitz1971}.
\end{proof}

\begin{remark}
For $\delta=0.03$, $\varepsilon=0.08$, $\mu=0.65$, $\alpha=0.30$,
$\sigma=0.90$, $\beta=0.45$, one obtains
$u_*\approx0.74150$, $v_*\approx0.56009$, and $\chi_c\approx0.60819$.
\end{remark}

\phantomsection\label{sec:r30-stationary-check} 

\par\medskip\noindent\textbf{Fredholm reduction and a divided-equation bifurcation.}\label{sec:r29-stationary}\quad 
Let $r>N$ and let the domain have the $C^{2,\gamma}$ regularity
assumed in Section~\ref{sec:stationary}. At the positive homogeneous equilibrium,
the stationary residual in $W^{2,r}(\Omega)^2$ is $C^1$ for $p>3$.
To justify the Fredholm assertion, lift the prescribed Neumann data
$(H,K)$ by functions in $W^{2,r}$, using
\[
\partial_\nu\psi=K,\qquad
\partial_\nu\phi=(H+\chi u_*K)/\delta.
\]
On the resulting homogeneous-Neumann subspace, compare the linearized
operator with the triangular reference operator
\[
\mathcal A_0(\phi,\psi)=
\bigl((-\delta\Delta+1)\phi+\chi u_*\Delta\psi,
(-\varepsilon\Delta+1)\psi\bigr).
\]
The second equation determines $\psi$ and the first then determines
$\phi$ by standard Neumann resolvent theory. Thus $\mathcal A_0$ is
an isomorphism $W^{2,r}_N(\Omega)^2\to L^r(\Omega)^2$.
The difference from the actual linearization consists of zero-order
terms, compact by $W^{2,r}\hookrightarrow L^r$. Consequently the
linearization is Fredholm of index zero, and the nonresonant modal
criterion in Lemma~\ref{lem:positive-linearization} is sufficient.

For the bifurcation at $\lambda=0$, let $e_j$ span the simple kernel,
choose a closed complement $Z$, and write $w=s(e_j+z)$.
The divided residual extends continuously through $s=0$ as
\[
\mathcal G(s,\chi,z)
=L_\chi(e_j+z)+|s|^{p-2}B_p(e_j+z)+sQ(\chi,e_j+z).
\]
For $p>3$ the map is $C^1$ in $(s,\chi,z)$; here $B_p$ is the
homogeneous $p$-diffusion residual and $Q$ collects the smooth
quadratic terms. The adjoint critical modal vector is proportional to
\[
\ell_j=\left(1,\frac{\delta k_j+\mu u_*}{c_*}\right),
\]
and its pairing with $\partial_\chi L_{\chi_j}e_j$ is
\[
-\frac{u_*k_jc_*}{\varepsilon k_j+d_*}\ne0.
\]
Fredholm index zero, simplicity and this transversality imply that
$D_{(\chi,z)}\mathcal G(0,\chi_j,0)$ is an isomorphism from
$\mathbb R\times Z$ to the residual space. The implicit-function
theorem yields the $C^1$ branch stated in
Theorem~\ref{thm:positive-bifurcation}. This argument does not require
a $C^2$ undivided residual for all $p>3$.

\label{sec:rigorous-crossing}
This section records two consequences of the stationary linearization which can be established without invoking the uncompleted nonlinear approximation argument. They also provide quantitative targets for the numerical continuation experiments.
\begin{proposition}[Spectral crossing and instability count]\label{prop:crossing}
Assume $\mu,\beta,\sigma,\delta,\varepsilon>0$ and $\alpha\ge0$, and let $(u_*,v_*)$ be the positive homogeneous equilibrium. Let $0=k_0<k_1\le k_2\le\cdots$ be the Neumann eigenvalues, counted with multiplicity. Set $c_*=\sigma-v_*>0$, $d_*=u_*+\beta$, and $a_*=\mu u_*$. Then the modal linearization is spectrally stable for all modes if and only if
\[
\chi<\chi_{\mathrm{spec}}(\Omega):=\min_{j\ge1}\frac{(\delta k_j+a_*)(\varepsilon k_j+d_*)+\alpha u_*c_*}{u_*k_jc_*}.
\]
At equality at least one mode has a zero eigenvalue, while for $\chi>\chi_{\mathrm{spec}}(\Omega)$ at least one mode has a strictly positive real eigenvalue. More precisely, the number of positive real eigenvalues, counted with modal multiplicity, equals the sum of multiplicities of Neumann modes for which $\chi>\chi(k_j)$.
\end{proposition}
\begin{proof}
The linearized Neumann boundary conditions are $\partial_\nu\phi=\partial_\nu\psi=0$: the second is prescribed, and the first follows from $\delta\partial_\nu\phi-\chi u_*\partial_\nu\psi=0$ and $\delta>0$. The Neumann eigenfunctions therefore diagonalize the spatial part. On the mode $k_j$ the evolution matrix is $B_\chi(k_j)$ in \eqref{eq:dynamicmatrix}, with
\[
\operatorname{tr}B_\chi(k_j)=-(\delta+\varepsilon)k_j-a_*-d_*<0,
\]
\[
\det B_\chi(k_j)=(\delta k_j+a_*)(\varepsilon k_j+d_*)+\alpha u_*c_*-\chi u_*k_jc_*.
\]
For $k_0=0$ the determinant is strictly positive. For each $j\ge1$, it is positive, zero, or negative according as $\chi<\chi(k_j)$, $\chi=\chi(k_j)$, or $\chi>\chi(k_j)$. A real $2\times2$ matrix with negative trace and positive determinant has both eigenvalues in the open left half-plane; if the determinant is negative, its two eigenvalues are real and of opposite sign. Since $\chi(k)\to+\infty$ as $k\to+\infty$, only finitely many modes are unstable at each fixed finite $\chi$. This proves the claims. The result concerns the spectrum of the linearization and does not assert nonlinear asymptotic stability.\end{proof}
\begin{proposition}[Sensitivity of the positive stationary branch]\label{prop:boundary-response}
Assume the hypotheses of Theorem~\ref{thm:lambda-branch} and $b\ge0$. Denote $\dot u=\left.\partial_\lambda u_\lambda\right|_{\lambda=0}$ and $\dot v=\left.\partial_\lambda v_\lambda\right|_{\lambda=0}$. Then $(\dot u,\dot v)$ is the unique solution of
\begin{align}
-\delta\Delta\dot u+\chi u_*\Delta\dot v+\mu u_*\dot u+\alpha u_*\dot v&=0&&\text{in }\Omega,\\
-\varepsilon\Delta\dot v-c_*\dot u+d_*\dot v&=0&&\text{in }\Omega,\\
\delta\partial_\nu\dot u-\chi u_*\partial_\nu\dot v&=b u_*^{q-1}&&\text{on }\partial\Omega,\\
\partial_\nu\dot v&=0&&\text{on }\partial\Omega.
\end{align}
Furthermore, its integral response satisfies
\[
\left(\mu u_*+\frac{\alpha u_*c_*}{d_*}\right)\int_\Omega\dot u\,dx= u_*^{q-1}\int_{\partial\Omega}b\,dS,
\]
so that $\left.\frac{d}{d\lambda}\int_\Omega u_\lambda\,dx\right|_{\lambda=0}>0$ whenever $b\not\equiv0$.
\end{proposition}
\begin{proof}
Differentiate the stationary equations and their boundary conditions at $\lambda=0$. The derivative of the boundary source $\lambda b u_\lambda^{q-1}$ is $bu_*^{q-1}$ at zero, with no contribution from $\partial_\lambda u_\lambda$ because of the prefactor $\lambda$. Invertibility of the stationary linearized operator gives existence and uniqueness. Integrating the first equation and applying the divergence theorem yields
\[
\mu u_*\int_\Omega\dot u+\alpha u_*\int_\Omega\dot v=\int_{\partial\Omega}bu_*^{q-1}.
\]
Integrating the second equation yields $d_*\int_\Omega\dot v=c_*\int_\Omega\dot u$. Substitution proves the identity and its strict positivity.\end{proof}
The stationary continuation experiments in Section~\ref{sec:mass-sensitivity} compare this derivative with centered differences.

\label{sec:spectral-extended}

\par\medskip\noindent\textbf{The continuous versus domain-specific instability thresholds.}\quad 
Write $a_*=\mu u_*$, $d_*=u_*+\beta$, $c_*=\sigma-v_*>0$. For $k>0$,
\[
\chi(k)=\frac{\delta\varepsilon k^2+(\delta d_*+\varepsilon a_*)k+a_*d_*+\alpha u_*c_*}{u_*c_*k}.
\]
Hence
\begin{equation}\label{eq:chi-decompose}
\chi(k)=\frac{\delta\varepsilon}{u_*c_*}k+\frac{\delta d_*+\varepsilon a_*}{u_*c_*}+\frac{a_*d_*+\alpha u_*c_*}{u_*c_*k}.
\end{equation}
Its unique minimizer on $(0,\infty)$ is
\[
k_{\rm opt}=\sqrt{\frac{a_*d_*+\alpha u_*c_*}{\delta\varepsilon}},
\]
and the corresponding minimum equals the formula for $\chi_c$ in Section~\ref{sec:stationary}. On a fixed bounded domain the admissible modes are instead the positive Neumann eigenvalues $k_j$; the first spectral crossing is
\[
\chi_{\rm spec}(\Omega)=\min_{j\ge1}\chi(k_j)\ge\chi_c.
\]
Equality is not automatic: it requires the minimizing continuous wave number to belong to the Neumann spectrum. In numerical comparisons the domain-specific threshold, not just the lower bound $\chi_c$, should be plotted.

\par\medskip\noindent\textbf{Linearized dynamics at the homogeneous state.}\quad 
For a Neumann mode of wave number $k\ge0$, linearization of the time-dependent system at $(u_*,v_*)$ gives the matrix
\begin{equation}\label{eq:dynamicmatrix}
B_\chi(k)=\begin{pmatrix}
-\delta k-\mu u_* & \chi u_*k-\alpha u_*\\
c_* & -\varepsilon k-d_*
\end{pmatrix}.
\end{equation}
Its trace is strictly negative:
\[
\operatorname{tr}B_\chi(k)=-\delta k-\mu u_*-\varepsilon k-d_*<0.
\]
Its determinant is
\[
\det B_\chi(k)=(\varepsilon k+d_*)D_\chi(k).
\]
Therefore each modal linearization has eigenvalues with negative real parts when $D_\chi(k)>0$, whereas $D_\chi(k)<0$ produces one positive real eigenvalue. At a simple crossing $D_\chi(k_j)=0$ the mode has a zero eigenvalue, consistently with the stationary bifurcation condition. This is a modal spectral statement; it is not, by itself, a nonlinear stability theorem for the PDE.

\par\medskip\noindent\textbf{A computable transversality check.}\quad 
At the simple crossing $k_j$, the derivative of the determinant is
\[
\frac{\partial}{\partial\chi}\det B_\chi(k_j)=-u_*k_jc_*\ne0.
\]
Because the other eigenvalue equals $\operatorname{tr}B_{\chi_j}(k_j)<0$, the zero eigenvalue crosses with nonzero speed. For a rigorous Crandall--Rabinowitz argument in $W^{2,r}$, this modal calculation must be paired with the Fredholm boundary-value operator and its adjoint range condition.

\phantomsection\label{sec:branch-stability}

We distinguish the linearized continuum problem from the stability of the
finite-dimensional semi-discrete approximation. In this section the
bifurcation experiment is conducted at $p=4$ and $\lambda=0$, on a
rotated ellipse; it is not a direct verification of the positive boundary
source existence assumptions $p>4$ and $\lambda>0$.

\par\medskip\noindent\textbf{Exact linearization and boundary operator.}\quad 
Let $(U,V)$ be a strictly positive stationary solution and put
$u=U+\eta$, $v=V+\zeta$. Define
\[
D_U=\bigl(|\nabla U|^{p-2}+\delta\bigr)I
 +(p-2)|\nabla U|^{p-4}\nabla U\otimes\nabla U,
\]
with the continuous extension at $\nabla U=0$ when $p>2$.
For smooth perturbations the linearized equations are
\begin{align}
\eta_t&=\nabla\!\cdot\bigl(D_U\nabla\eta-\chi\eta\nabla V
 -\chi U\nabla\zeta\bigr)
 +\bigl(\mu(1-2U)-\alpha V\bigr)\eta-\alpha U\zeta,\\
\zeta_t&=\varepsilon\Delta\zeta+(\sigma-V)\eta-(U+\beta)\zeta.
\end{align}
Their boundary conditions are
\begin{align}
\bigl(D_U\nabla\eta-\chi\eta\nabla V-\chi U\nabla\zeta\bigr)\cdot\nu
 &=\lambda(q-1)bU^{q-2}\eta,\\
\partial_\nu\zeta&=0.
\end{align}
The source term on the boundary is retained even when $\lambda>0$.
Since $\xi^TD_U\xi\ge\delta|\xi|^2$, the first diagonal principal
part is uniformly elliptic. The full principal diffusion matrix is
upper triangular with positive diagonal blocks $D_U$ and
$\varepsilon I$. A weighted form argument below establishes analytic
semigroup generation in $L^2$, without claiming nonlinear maximal regularity.

\subsection{A sectorial realization in a weighted $L^2$ space}

The following result removes the semigroup-generation assumption from the
\emph{linear} part of Theorem~\ref{thm:conditional-stability}.
It does not, by itself, provide the differentiable nonlinear semiflow.

\begin{proposition}[Analytic semigroup and compact resolvent]\label{prop:weighted-sectorial}
Let $\Omega\subset\mathbb R^N$ be bounded and Lipschitz, $p>2$, and
$\delta,\varepsilon>0$. Suppose $U,V\in W^{1,\infty}(\Omega)$,
$U\ge c_*>0$, and $D_U\in L^\infty(\Omega;\mathbb R^{N\times N})$
is symmetric with $D_U\ge\delta I$ almost everywhere. Assume
$b\in L^\infty(\partial\Omega)$ and the parameters are finite.
The divergence-form linearization with its natural coupled flux boundary
condition defines an operator $L$ on $L^2(\Omega)^2$ which generates
an analytic $C_0$-semigroup and has compact resolvent.
For this realization, $s(L)<0$ implies that, for every
$0<\omega'<-s(L)$, there exists $C_{\omega'}$ such that
\[
\|e^{tL}z\|_{L^2(\Omega)^2}
 \le C_{\omega'}e^{-\omega't}\|z\|_{L^2(\Omega)^2},\qquad t\ge0.
\]
\end{proposition}
\begin{proof}
Write $z=(\eta,\zeta)$, $w=(\phi,\psi)$ and choose $K>0$.
On $H=L^2(\Omega)\times L^2(\Omega)$ use the equivalent scalar product
$\langle z,w\rangle_{H_K}=(\eta,\phi)_2+K(\zeta,\psi)_2$.
Let $\mathcal V=H^1(\Omega)^2$ and put
$a_1=\mu(1-2U)-\alpha V$, $a_2=\sigma-V$, $a_3=U+\beta$,
$c=\lambda(q-1)bU^{q-2}$.
Define the form
\begin{align*}
\mathfrak a_K(z,w)={}&\int_\Omega
 (D_U\nabla\eta-\chi\eta\nabla V-\chi U\nabla\zeta)
 \cdot\nabla\overline\phi
 +K\varepsilon\int_\Omega\nabla\zeta\cdot\nabla\overline\psi\\
&-\int_\Omega(a_1\eta-\alpha U\zeta)\overline\phi
 -K\int_\Omega(a_2\eta-a_3\zeta)\overline\psi
 -\int_{\partial\Omega}c\eta\overline\phi.
\end{align*}
The trace inequality, for every $\theta>0$,
$\|\eta\|_{L^2(\partial\Omega)}^2
\le\theta\|\nabla\eta\|_2^2+C_\theta\|\eta\|_2^2$,
controls the boundary contribution. By Young's inequality,
\[
\chi\|U\|_\infty\|\nabla\zeta\|_2\|\nabla\eta\|_2
\le \frac\delta4\|\nabla\eta\|_2^2
 +\frac{\chi^2\|U\|_\infty^2}{\delta}\|\nabla\zeta\|_2^2.
\]
The term with $\eta\nabla V$ is bounded by
$\delta\|\nabla\eta\|_2^2/4+C\|\eta\|_2^2$.
Choose $K$ so large that
$K\varepsilon>2\chi^2\|U\|_\infty^2/\delta$.
The remaining zero-order terms are bounded in $H_K$. Thus for some
$\omega,c_0>0$,
\[
\operatorname{Re}\mathfrak a_K(z,z)+\omega\|z\|_{H_K}^2
\ge c_0(\|\eta\|_{H^1}^2+\|\zeta\|_{H^1}^2).
\]
All coefficients are bounded, so $\mathfrak a_K$ is continuous on
$\mathcal V\times\mathcal V$. Its shifted version is a closed,
sectorial form on $H_K$. The associated operator $A_K$ is
$m$-sectorial up to a scalar shift; hence $L=-A_K$ generates an
analytic semigroup. The form identity integrates the divergence terms
by parts and incorporates the stated natural boundary conditions.
Since $\mathcal V\hookrightarrow H_K$ is compact, the resolvent is
compact. The analytic semigroup is immediately compact for $t>0$;
its growth bound therefore equals the spectral bound. The spectral
mapping and semigroup growth theorem yield the claimed estimate.
The weighted and unweighted $L^2$ norms are equivalent.
\end{proof}
\begin{remark}[Scope of the result]
Proposition~\ref{prop:weighted-sectorial} concerns the $L^2$ form
realization, with the flux boundary condition understood weakly. It
neither proves maximal $L^r$ regularity nor the existence of a local
$C^1$ nonlinear semiflow for the quasilinear boundary problem.
Moreover, the finite-element eigenvalues do not certify $s(L)<0$.
\end{remark}

\begin{theorem}[Conditional continuum linearized stability]\label{thm:conditional-stability}
Assume $\Omega$ has smooth boundary, $U,V$ are sufficiently regular
and strictly positive, and the nonlinear parabolic boundary-value
problem generates a local $C^1$ semiflow on a Banach phase space $X$.
Suppose its derivative at $(U,V)$ is the $L^2$ form realization $L$
of Proposition~\ref{prop:weighted-sectorial}, and the nonlinear remainder satisfies the
hypotheses of the principle of linearized stability in $X$.
If
\[s(L):=\sup\{\operatorname{Re}z:z\in\sigma(L)\}<0\]
then $(U,V)$ is
locally exponentially asymptotically stable in $X$. More precisely,
for every $0<\omega'<-s(L)$ there exist $r,C>0$ such that
\[
\| (u(t),v(t))-(U,V)\|_X
\le C e^{-\omega't}\|(u_0,v_0)-(U,V)\|_X
\]
for initial perturbations of $X$-norm at most $r$.
\end{theorem}
\begin{proof}
Write the perturbation evolution as $z_t=Lz+N(z)$ in the local
semiflow coordinates. By the assumed differentiability,
$N(0)=DN(0)=0$. The analytic-semigroup and growth-bound assumptions
provide exponential decay of $e^{tL}$ at any rate below $-s(L)$.
The assumed nonlinear stability principle (equivalently, its local
variation-of-constants estimate in the chosen phase space) absorbs
the higher-order remainder for sufficiently small initial data,
yielding the stated exponential estimate.
\end{proof}
\begin{remark}[Proof obligations for the continuous PDE]
This theorem is conditional: for the $p$-Laplacian taxis system with
nonlinear flux one must still establish the $C^1$ semiflow,
complementing conditions for the nonlinear problem, appropriate
maximal regularity and the precise phase-space mapping properties. The
numerical spectrum below does not establish these hypotheses, nor
uniform negativity of the continuous spectral bound.
\end{remark}

\par
\begin{figure}[htbp]\centering
\includegraphics[width=.95\linewidth]{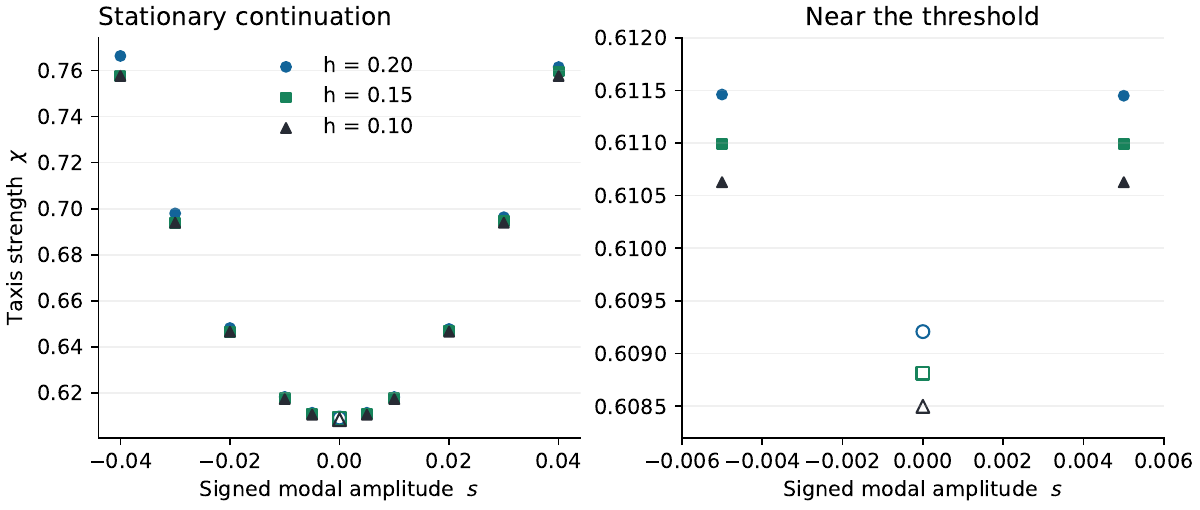}
\caption{Signed stationary continuation on the ellipse. Filled symbols denote converged nonconstant states. Open symbols mark the thresholds obtained independently from the discrete Neumann modes. The right panel resolves the crossings at zero amplitude.}\label{fig:r23-signed}
\end{figure}

\medskip\noindent\textbf{Neumann-mode thresholds and signed numerical branches.}\quad 
We compute the selected Neumann mode and its nonconstant branch at $p=4$ and $\lambda=0$. Figure~\ref{fig:r23-signed} compares the continuation data with the predicted crossing on each mesh. The threshold values at zero amplitude are obtained from the discrete Neumann spectrum (Table~\ref{tab:stability-mesh}). Reducing $h$ from 0.20 to 0.10 shifts this threshold by about $7.1\times10^{-4}$.

\par
\begin{figure}[htbp]
\centering\includegraphics[width=.94\linewidth]{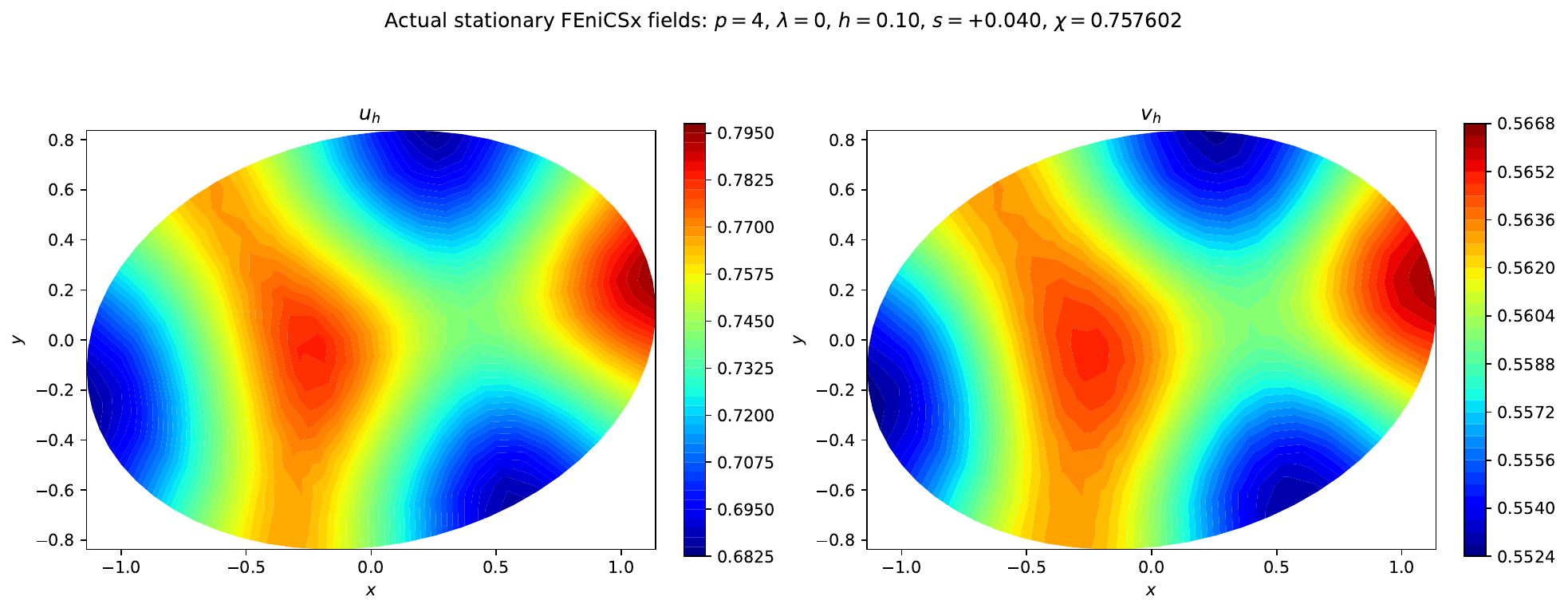}
\caption{Computed nonhomogeneous stationary solutions $(u_h,v_h)$ on the
elliptic domain for the positive modal amplitude $s=+0.04$, with
$h=0.10$, $p=4$, $\lambda=0$ and $\chi\approx0.7576024$.
}
\label{fig:r25-fields-positive}
\end{figure}

\begin{figure}[htbp]
\centering\includegraphics[width=.94\linewidth]{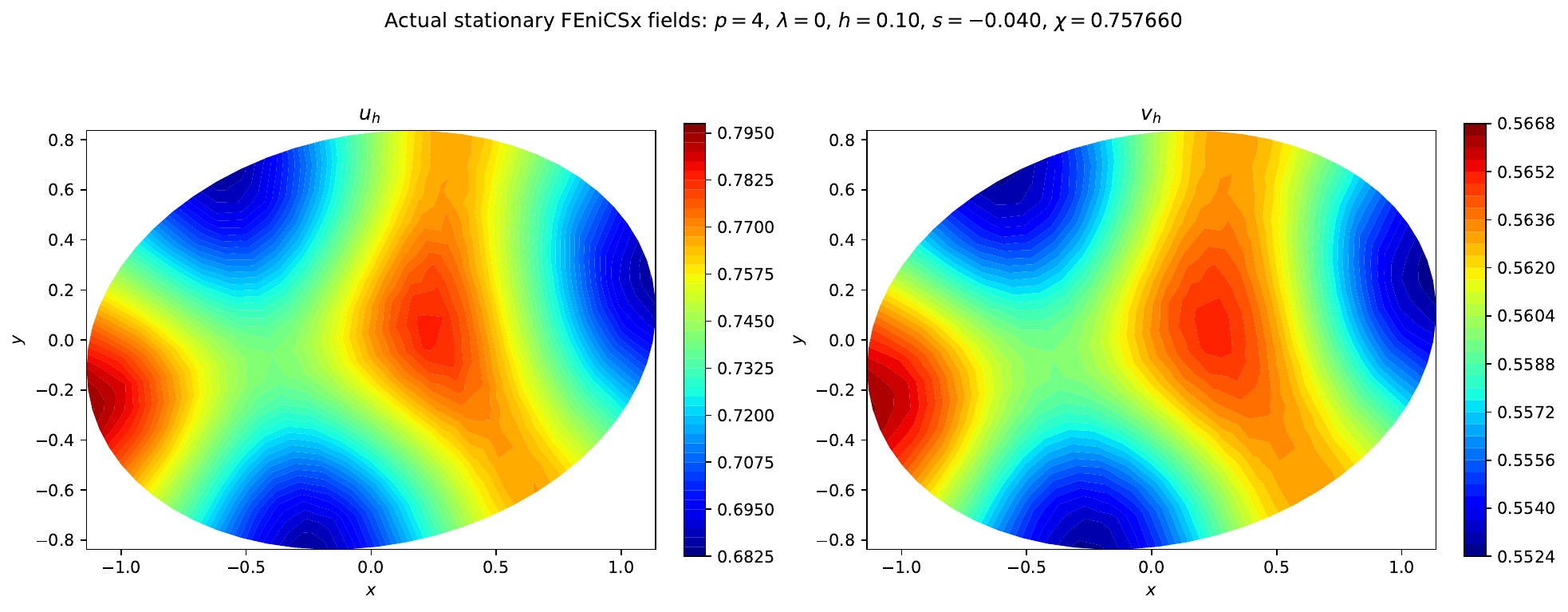}
\caption{Computed stationary fields $(u_h,v_h)$ on the opposite branch,
$s=-0.04$, with the same mesh and coefficients and
$\chi\approx0.7576601$.}
\label{fig:r25-fields-negative}
\end{figure}

\medskip\noindent\textbf{Computed stationary concentration fields on the elliptic domain.}\quad 
\label{subsec:real-stationary-fields}
The concentration fields illustrate the spatial structure of the continued mode. The two branches are
computed on the same elliptic domain with $P_1$ elements at $h=0.10$,
$p=4$ and $\lambda=0$. The parameter $\chi$ is continued together with
the stationary state under the signed modal constraint. Figures~\ref{fig:r25-fields-positive} and~\ref{fig:r25-fields-negative} show the density and environmental field at opposite signed amplitudes.

\begin{figure}[t]
\centering\includegraphics[width=.91\linewidth]{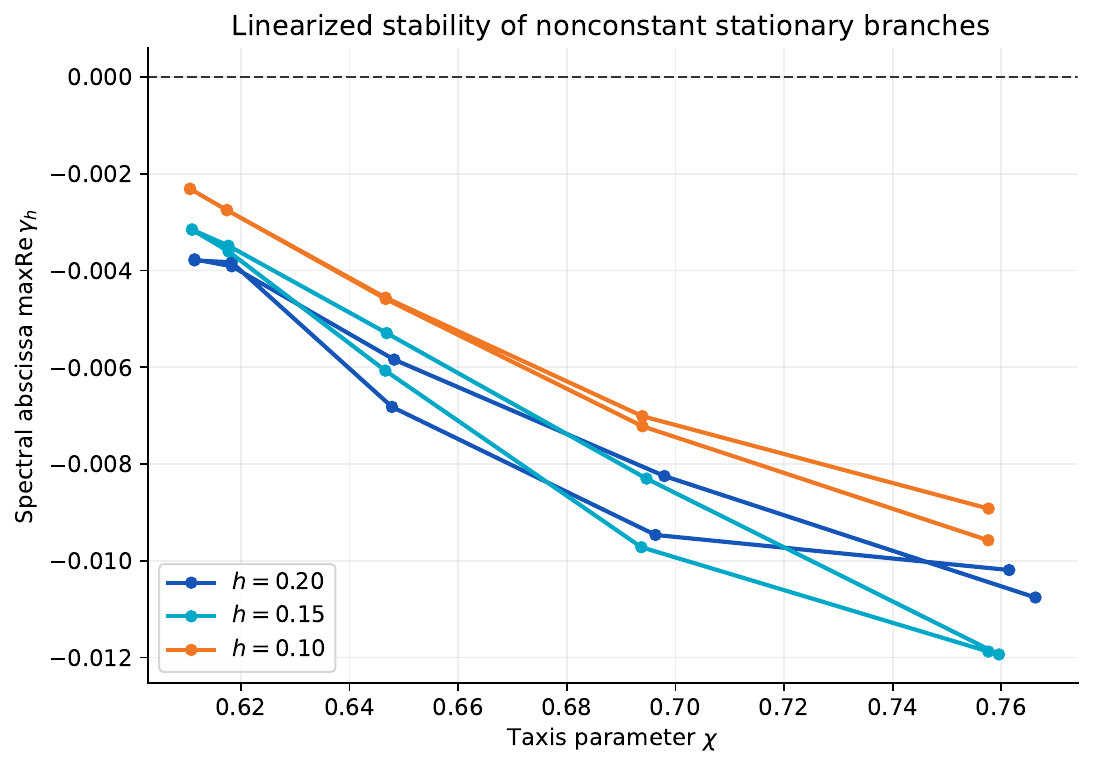}
\caption{Computed discrete spectral abscissae along both signed branches.
The zero line separates linear instability from asymptotic stability
of the semi-discrete system.}\label{fig:stability-abscissa}
\end{figure}

The opposite signed branches should be interpreted together with
Figures~\ref{fig:r23-signed} and~\ref{fig:stability-abscissa}:
their discrete spectral stability is tested separately from their
nonlinear stationary residual. These $p=4$, $\lambda=0$ examples do not
verify the $p>4$, $\lambda>0$ global-solvability regime.

\par
\begin{figure}[t]
\centering\includegraphics[width=.91\linewidth]{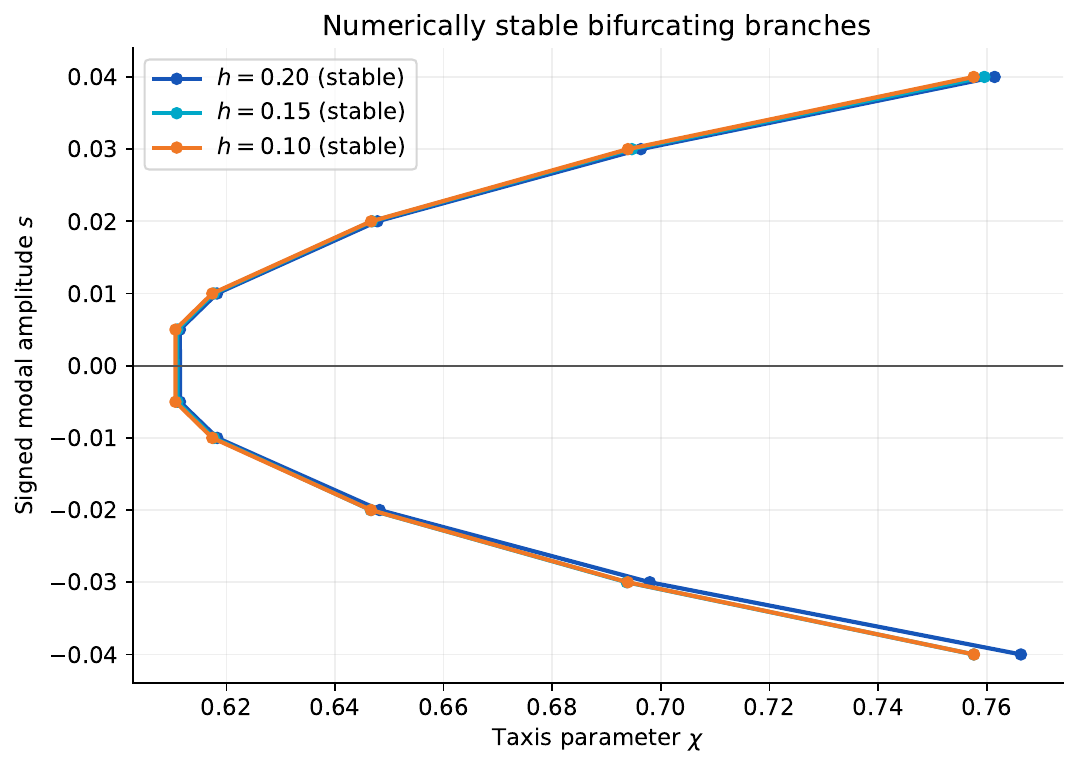}
\caption{Nonconstant finite-element branches and the stability
classification at the 30 sampled states. Connecting lines are visual
guides, not a certification of stability between samples.}
\label{fig:stability-bifurcation}
\end{figure}

\medskip\noindent\textbf{Finite-element spectral problem and reproducible diagnostics.}\quad 
Let $M_h$ be the scalar $P_1$ mass matrix and $J_h$ the Jacobian of
the assembled stationary residual at a converged state
$(U_h,V_h)$. The linearized semi-discrete evolution satisfies
\[
\operatorname{diag}(M_h,M_h)\dot z_h=-J_h z_h,
\qquad -J_hw_h=\gamma_h\operatorname{diag}(M_h,M_h)w_h.
\]
For each mesh and signed modal amplitude, all generalized
eigenvalues were evaluated and the spectral abscissa
$a_h=\max\operatorname{Re}\gamma_h$ was recorded. The experiment uses
$\delta=0.03$, $\varepsilon=0.08$, $\mu=0.65$, $\alpha=0.30$,
$\sigma=0.90$, $\beta=0.45$, $p=4$, and $\lambda=0$.
The amplitudes are $s=\pm0.005,\pm0.01,\pm0.02,\pm0.03,\pm0.04$.
\begin{table}[t]
\centering\caption{Discrete Neumann-mode thresholds and degrees of freedom
for the bifurcation experiment.}\label{tab:stability-mesh}
\begin{tabular}{rrrrr}\toprule
$h$ & Nodes & Triangles & Eigenvalues per state & $\chi_{j,h}$\\\midrule
0.20&100&158&200&0.60920828\\
0.15&146&248&292&0.60881430\\
0.10&304&543&608&0.60849864\\\bottomrule
\end{tabular}
\end{table}
All 30 computed states have $a_h<0$ (see the accompanying
\texttt{branch\_stability.csv}). For example, on the finest mesh,
$a_h=-0.00891957$ at $s=-0.04$ and $a_h=-0.00957488$ at $s=+0.04$.
Thus the listed states are linearly asymptotically stable as
\emph{finite-dimensional semi-discrete equilibria}. This does not
establish continuum stability or stability uniformly in $h$.
The sampled states and their stability classifications are shown in Figure~\ref{fig:stability-bifurcation}.

\begin{figure}[t]
\centering\includegraphics[width=.94\linewidth]{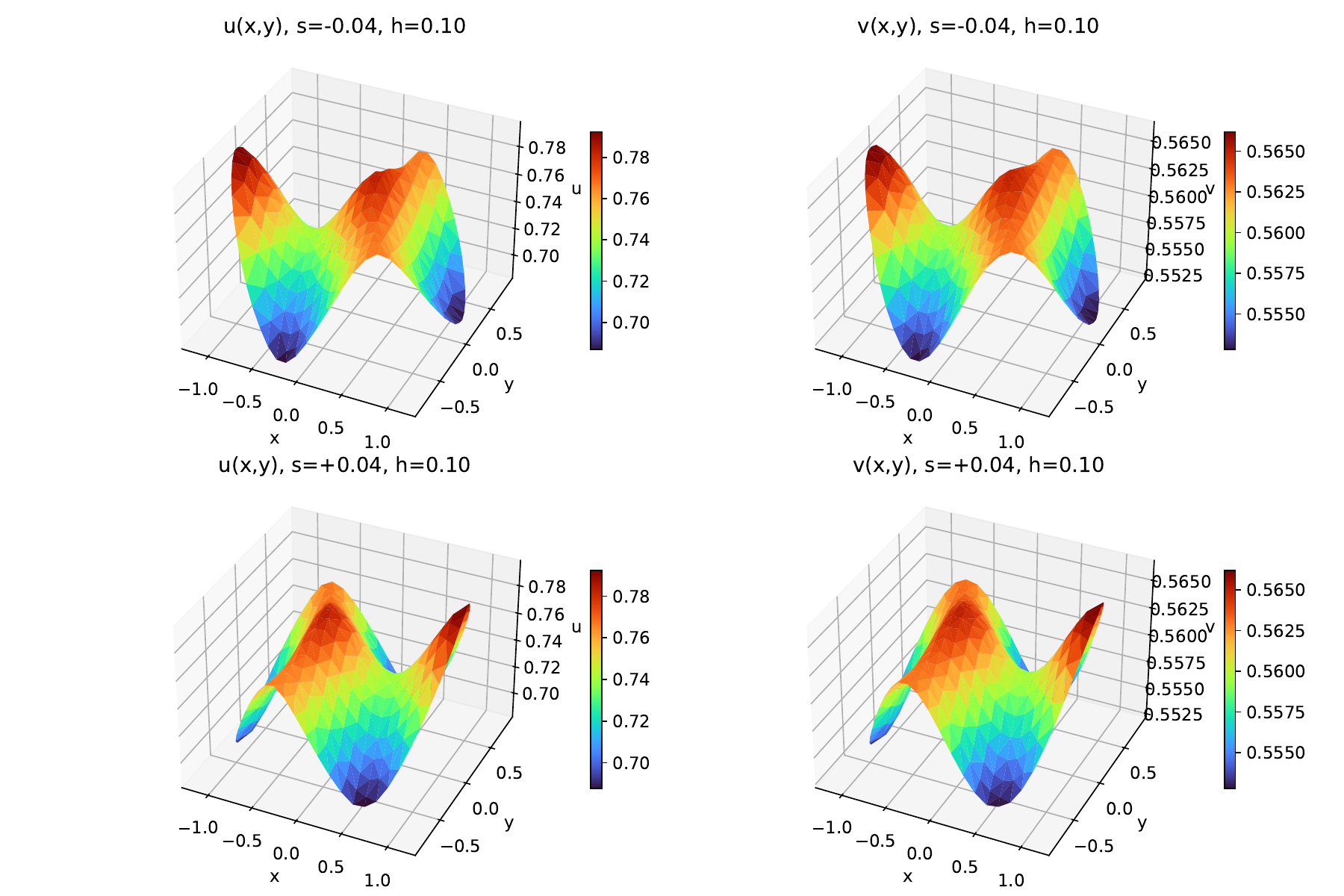}
\caption{Height-field renderings of the computed stationary fields
on the two-dimensional ellipse for representative signed amplitudes.
These are not volumetric three-dimensional simulations.}
\label{fig:stability-fields}
\end{figure}

The two spatial profiles are shown in Figure~\ref{fig:stability-fields}.

\par\medskip\noindent\textbf{Limits of the numerical evidence.}\quad 
A small nonlinear residual and negative finite-dimensional spectral
abscissa are distinct diagnostics. Neither proves a continuum
convergence rate. Comparisons of interpolated nodal fields on
non-nested meshes are exploratory until the original mesh
connectivity, a common quadrature rule, and a consistent mode
normalization are used. Stability of the full PDE remains an open
verification task in this manuscript.

\section{Energy estimates and conditional global weak solvability}

\label{sec:apriori}

\par\medskip\noindent\textbf{Invariant region and mass.}\quad 

\begin{lemma}[Positivity and invariant upper bound]\label{lem:positivity}
With $s_-=\max\{-s,0\}$, the truncated backward-Euler approximation satisfies
\[
u^n\ge0,\qquad 0\le v^n\le V_*:=\max\{\|v_0\|_\infty,\sigma\}.
\]
\end{lemma}

\begin{proof}
Test the discrete $u$ equation by $-(u^n)_-$. The truncated lower-order terms
vanish on $\{u^n<0\}$ and monotonicity gives $(u^n)_-=0$. Then use
$-(v^n)_-$ and $(v^n-V_*)_+$ in the $v$ equation.
\end{proof}

\begin{lemma}[Mass balance]\label{lem:mass}
For smooth nonnegative solutions,
\begin{equation}\label{eq:mass}
M'(t)=\mu\int_\Omega u(1-u)-\alpha\int_\Omega uv+\lambda\int_{\partial\Omega}bu^{q-1},\qquad M(t)=\int_\Omega u.
\end{equation}
If $\lambda\le0$, then $M(t)\le e^{\mu t}M(0)$. If $\lambda>0$ and
$1<q\le2$, with $A(t)=\int_0^t\|\nabla u\|_p^p$, then
\begin{equation}\label{eq:source-mass}
\sup_{0\le s\le t}M(s)\le C_{T,\lambda}(1+A(t)^{1/p}).
\end{equation}
\end{lemma}

\begin{proof}
For $q\le2$, $s^{q-1}\le1+s$. The $W^{1,1}$ trace inequality gives
\[
\int_{\partial\Omega}u\le C(\|\nabla u\|_{L^1}+M)\le C(\|\nabla u\|_{L^p}+M).
\]
Hence $M'\le C_\lambda(1+M+\|\nabla u\|_p)$, and Gronwall followed by
H\"older in time yields \eqref{eq:source-mass}.
\end{proof}

\subsection{Coupled energy estimates}

\begin{lemma}\label{lem:v-est}
For smooth nonnegative solutions,
\begin{align}\label{eq:v-est-2}
\frac12\frac d{dt}\|\nabla v\|_2^2+\varepsilon\|\Delta v\|_2^2+\beta\|\nabla v\|_2^2+\int u|\nabla v|^2
=\int(\sigma-v)\nabla u\cdot\nabla v.
\end{align}
Moreover,
\[
\left|\int(\sigma-v)\nabla u\cdot\nabla v\right|\le\frac\delta4\|\nabla u\|_2^2+C_*\|\nabla v\|_2^2.
\]
\end{lemma}

\begin{proof}
Test the $v$ equation by $-\Delta v$ and use $\partial_\nu v=0$ and
$0\le v\le V_*$.
\end{proof}

\begin{lemma}[Taxis estimate]\label{lem:taxis}
Assume $p>\max\{N,4N/(N+1)\}$ and put
\[
\theta=\frac{3Np}{4(Np-N+p)},\qquad \rho=\frac{Np-4N+4p}{Np-4N+p}.
\]
Then for every $\eta>0$,
\begin{equation}\label{eq:taxis-general}
\chi\left|\int u\nabla v\cdot\nabla u\right|\le\frac\varepsilon4\|\Delta v\|_2^2+\eta\|\nabla u\|_p^p+C_\eta(1+M^\rho+M^4).
\end{equation}
\end{lemma}

\begin{proof}
Since $\partial_\nu v=0$,
\[
\int u\nabla v\cdot\nabla u=-\frac12\int u^2\Delta v.
\]
Thus it suffices to control $\|u\|_4^4$. The $L^1$-based
Gagliardo--Nirenberg inequality gives
\[
\|u\|_4^4\le C\|\nabla u\|_p^{4\theta}M^{4(1-\theta)}+CM^4,
\]
and Young's inequality yields the result.
\end{proof}

\begin{lemma}[Boundary energy]\label{lem:boundary}
If $\lambda\le0$, then $\lambda\int_{\partial\Omega}bu^q\le0$.
If $\lambda>0$ and $1<q\le2$, then
\begin{equation}\label{eq:positive-boundary-energy}
\lambda\int_{\partial\Omega}bu^q\le\eta\|\nabla u\|_p^p+C_{\eta,\lambda}(1+\|u\|_2^2).
\end{equation}
\end{lemma}

\begin{proposition}[Global coupled energy estimate]\label{prop:energy}
Assume either
\[
\text{(i) }\lambda\le0,\quad p>\max\{N,4N/(N+1)\},
\qquad\text{or}\qquad
\text{(ii) }\lambda>0,\quad 1<q\le2,\quad p>4.
\]
Then
\begin{align}\label{eq:energy-final}
&\sup_{0\le t\le T}(\|u(t)\|_2^2+\|v(t)\|_{H^1}^2)+\int_0^T\|\nabla u\|_p^p+\delta\int_0^T\|\nabla u\|_2^2 \\
&\quad+\varepsilon\int_0^T\|\Delta v\|_2^2+\beta\int_0^T\|\nabla v\|_2^2+\int_0^T\!\!\int u|\nabla v|^2\le C_T.
\end{align}
No smallness assumption on $\chi$ or on a finite positive $\lambda$ is used.
\end{proposition}

\begin{proof}
Testing the $u$ equation by $u$ gives
\[
\frac12\frac d{dt}\|u\|_2^2+\|\nabla u\|_p^p+\delta\|\nabla u\|_2^2
=\chi\int u\nabla v\cdot\nabla u+\mu\|u\|_2^2-\mu\int u^3-\alpha\int u^2v+\lambda\int_{\partial\Omega}bu^q.
\]
For $\lambda\le0$, the mass is bounded and Lemma~\ref{lem:taxis} reduces
to a constant plus a small multiple of $\|\nabla u\|_p^p$; adding
\eqref{eq:v-est-2} and applying linear Gronwall gives the estimate.

For $\lambda>0$, set $E(t)=\|u(t)\|_2^2+\|\nabla v(t)\|_2^2$ and
$A(t)=\int_0^t\|\nabla u\|_p^p$. Then
\[
E(t)+c_0A(t)\le C_T+C\int_0^tE(s)\,ds+C\int_0^t(M(s)^\rho+M(s)^4)\,ds.
\]
Using \eqref{eq:source-mass},
\[
\sup_{s\le t}M(s)\le C_T(1+A(t)^{1/p}).
\]
Moreover
\[
p-\rho=\frac{(p-4)(Np-N+p)}{Np-4N+p}>0.
\]
Thus $\rho/p<1$ and $4/p<1$, and Young's inequality absorbs the resulting
powers of $A$. A final linear Gronwall argument yields \eqref{eq:energy-final}.
\end{proof}

\begin{lemma}[Time derivatives]\label{lem:time-deriv}
Under Proposition~\ref{prop:energy},
\[
u_t\in L^{p'}(0,T;X'),\qquad
v_t\in L^2(0,T;L^2(\Omega)).
\]
\end{lemma}

\begin{proof}
Since $p>N$, $X\hookrightarrow L^\infty$ and $p'\le2$, so
\[
\|u\nabla v\|_{L^{p'}}\le C\|u\|_{L^\infty}\|\nabla v\|_{L^2}.
\]
The remaining terms follow from the energy and trace estimates.
\end{proof}

\begin{proposition}[Conditional passage from Rothe approximations to weak solutions]\label{thm:existence}
Let $N\le3$, $p>4$, $1<q\le2$, and let $\lambda,\chi$ be finite. Suppose that the coupled truncated Rothe scheme defined in Section~\ref{sec:integrated-rothe} has nonnegative solutions for a sequence $(\tau_j,R_j,\kappa_j)$ with $\tau_j\downarrow0$, $R_j\uparrow\infty$, $\kappa_j\downarrow0$, and that the uniform bounds, time-compactness, work-term convergence, and energy-limsup conditions (H1)--(H4) in Proposition~\ref{prop:conditional-minty} hold. Then a subsequence converges to a nonnegative weak solution of \eqref{eq:main}, with the nonlinear diffusion identified as $(|\nabla u|^{p-2}+\delta)\nabla u$.
\end{proposition}
\begin{proof}
The discrete endpoint convergence and the energy comparison in Proposition~\ref{prop:conditional-minty} yield the limsup inequality. The variable-regularization Minty lemma (Lemma~\ref{lem:minty-variable}) identifies the diffusion. Strong convergence of the work terms identifies the taxis, reaction and boundary contributions in the weak formulation. Nonnegativity follows from weak closedness of the positive cone. The initial data are recovered from weak temporal continuity and the assumed strong approximation of initial values. This argument is conditional on (H1)--(H4); it does not assert that all four conditions have already been proved for the original data.\end{proof}

\begin{remark}
In the dissipative regime the threshold is $p>2$ for $N=1$, $p>8/3$ for
$N=2$, and $p>3$ for $N=3$. In dimension $3$, Liu--Zhou require
$p>(1+\sqrt{13})/2\approx2.30$.
\end{remark}

\begin{remark}
The source theorem covers every finite $\lambda>0$ for $1<q\le2$. The sharp
global-existence/blow-up threshold for the superlinear source $q>2$ remains open.
\end{remark}

\label{sec:verification-r10}
This section separates estimates that follow rigorously from the stated regularity from approximation-level assertions requiring an additional construction. In particular, the computations below are not a substitute for the unresolved positivity argument described in Section~\ref{sec:extended}.

\subsection{Exact energy identities and quantitative taxis absorption}

For a sufficiently smooth nonnegative solution, set $U(t)=\|u(t)\|_2^2$, $V(t)=\|\nabla v(t)\|_2^2$, $G(t)=\|\nabla u(t)\|_p^p$, and $H(t)=\|\Delta v(t)\|_2^2$. Testing the first equation by $u$ and the second by $-\Delta v$ gives the exact relations
\begin{align}
\frac12 U'+G+\delta\|\nabla u\|_2^2
&=\chi\int_\Omega u\nabla v\cdot\nabla u+\mu U-\mu\int_\Omega u^3-\alpha\int_\Omega u^2v+\lambda\int_{\partial\Omega}bu^q,\label{eq:r10-u}\\
\frac12 V'+\varepsilon H+\beta V+\int_\Omega u|\nabla v|^2
&=\int_\Omega(\sigma-v)\nabla u\cdot\nabla v.\label{eq:r10-v}
\end{align}
Indeed, $\partial_\nu v=0$ implies
\begin{align}
\int_\Omega u\nabla v\cdot\nabla u
&=\frac12\int_\Omega\nabla v\cdot\nabla(u^2)
=-\frac12\int_\Omega u^2\Delta v,\\
\int_\Omega u(\sigma-v)(-\Delta v)
&=\int_\Omega(\sigma-v)\nabla u\cdot\nabla v-\int_\Omega u|\nabla v|^2.
\end{align}
Writing $B=\max\{\|v_0\|_\infty,\sigma\}$, Young's inequality yields
\begin{align}
\left|\int_\Omega(\sigma-v)\nabla u\cdot\nabla v\right|
&\le (\sigma+B)\|\nabla u\|_2\|\nabla v\|_2\\
&\le\frac\delta4\|\nabla u\|_2^2+\frac{(\sigma+B)^2}{\delta}V,\label{eq:r10-cross}\
\chi\left|\int_\Omega u\nabla v\cdot\nabla u\right|
&\le\frac\chi2\|u\|_4^2\|\Delta v\|_2\\
&\le\frac\varepsilon4 H+\frac{\chi^2}{4\varepsilon}\|u\|_4^4.\label{eq:r10-taxis}
\end{align}
For $M=\|u\|_1$, the interpolation identity
\[
\frac14=\theta\left(\frac1p-\frac1N\right)+1-\theta,
\qquad \theta=\frac{3Np}{4(Np-N+p)}
\]
gives
\begin{align}
\|u\|_4^4&\le C\bigl(\|\nabla u\|_p^{4\theta}M^{4(1-\theta)}+M^4\bigr),\\
\|\nabla u\|_p^{4\theta}M^{4(1-\theta)}
&=G^{a}\bigl(M^\rho\bigr)^{1-a},\\
&\le a\eta G+(1-a)\eta^{-a/(1-a)}M^\rho\qquad(\eta>0).
\end{align}
Here $a=4\theta/p$ and $\rho=4(1-\theta)/(1-a)$. The final inequality is the weighted arithmetic--geometric mean inequality. Combining \eqref{eq:r10-u}--\eqref{eq:r10-taxis} gives, with a suitable $c_0>0$,
\begin{align}
\frac12(U+V)' +c_0G+\frac\delta2\|\nabla u\|_2^2
+\frac\varepsilon2H+\beta V+\int_\Omega u|\nabla v|^2\notag\\
&\le C(1+U+V+M^\rho+M^4)+\lambda\int_{\partial\Omega}bu^q.
\label{eq:r10-coupled}
\end{align}
For $\lambda>0$ and $1<q\le2$, the compact trace estimate, with $p>N$, yields
\[
\lambda\int_{\partial\Omega}bu^q\le\eta G+C_{\eta,\lambda}(1+U).
\]
Taking $\eta<c_0/2$ and integrating in time produces
\begin{equation}\label{eq:r10-integrated}
E(t)+c_1A(t)\le E(0)+C_T+C\int_0^t E(s)\,ds+C\int_0^t(M(s)^\rho+M(s)^4)\,ds,
\end{equation}
where $E=U+V$ and $A(t)=\int_0^tG(s)\,ds$. The mass equation and the $W^{1,1}$ trace estimate imply
\begin{align}
M'(t)&\le \mu M(t)+\lambda\|b\|_\infty\int_{\partial\Omega}(1+u)\\
&\le C_{\lambda}\bigl(1+M(t)+\|\nabla u(t)\|_p\bigr),\\
M(t)&\le e^{C_\lambda t}\left[M(0)+C_\lambda t+C_\lambda\int_0^t\|\nabla u(s)\|_p\,ds\right]\\
&\le C_{T,\lambda}\left(1+A(t)^{1/p}\right).
\end{align}
Consequently, for $p>4$, $\rho<p$ and
\begin{align}
\int_0^t\bigl(M(s)^\rho+M(s)^4\bigr)\,ds
&\le C_{T,\lambda}\bigl(1+A(t)^{\rho/p}+A(t)^{4/p}\bigr)\\
&\le C_{T,\lambda,\eta}+\eta A(t).
\end{align}
Choosing $\eta<c_1/2$ in \eqref{eq:r10-integrated} and using Gronwall yields
\[
\sup_{0\le t\le T}E(t)+A(T)+\int_0^T\bigl(\|\nabla u\|_2^2+\|\Delta v\|_2^2+u|\nabla v|^2\bigr)\,dt\le C_T.
\]
All estimates in this subsection are conditional on smoothness or on an approximation admitting the indicated tests and comparison bounds; the constants are independent of regularization parameters only if these hypotheses are established uniformly.

\par\medskip\noindent\textbf{Quantitative time-derivative bounds.}\quad 
Suppose the preceding bounds hold uniformly for an approximate sequence and $p>N$, $p\ge2$. Since $W^{1,p}(\Omega)\hookrightarrow L^\infty(\Omega)$ and $p'\le2$, for $\varphi\in W^{1,p}(\Omega)$,
\begin{align}
\left|\int_\Omega u\nabla v\cdot\nabla\varphi\right|
&\le\|u\|_\infty\|\nabla v\|_2\|\nabla\varphi\|_2\\
&\le C\|u\|_{W^{1,p}}\|\nabla v\|_2\|\varphi\|_{W^{1,p}},\\
\|u\nabla v\|_{L^{p'}(0,T;L^{p'})}
&\le C\|u\|_{L^p(0,T;W^{1,p})}\|\nabla v\|_{L^\infty(0,T;L^2)},
\end{align}
where the last line uses $p'\le p$ and the finite-measure embedding $L^2(\Omega)\hookrightarrow L^{p'}(\Omega)$. Likewise,
\begin{align}
\||\nabla u|^{p-2}\nabla u\|_{L^{p'}(0,T;L^{p'})}^{p'}
&=\int_0^T\|\nabla u\|_p^p\,dt,\\
\left|\int_{\partial\Omega}bu^{q-1}\varphi\right|
&\le C\|u\|_{W^{1,p}}^{q-1}\|\varphi\|_{W^{1,p}}.
\end{align}
For $q\le2\le p$, the latter is bounded in $L^{p'}(0,T)$, while $u^2$ and $uv$ belong to $L^\infty(0,T;L^2)$ the safe estimate is $\|u^2\|_{X'}\le C\|u\|_2^2$ by $X\hookrightarrow L^\infty$, and $\|uv\|_{X'}\le C\|v\|_\infty\|u\|_1$. Thus, using the invariant bound on $v$,
\[
\|\partial_tu\|_{L^{p'}(0,T;X')}\le C_T.
\]
For the environmental equation, $\Delta v\in L^2(0,T;L^2)$ and $u,v\in L^\infty(0,T;L^2)$ imply
\[
\|\partial_tv\|_{L^2(0,T;L^2)}\le\varepsilon\|\Delta v\|_{L^2L^2}+\sigma\|u\|_{L^2L^2}+B\|u\|_{L^2L^2}+\beta\|v\|_{L^2L^2}\le C_T.
\]
These bounds supply the compactness inputs, but strong convergence of the taxis product additionally requires an explicitly justified compactness argument for $\nabla v$.

\par\medskip\noindent\textbf{Boundary trace convergence: an explicit sufficient criterion.}\quad 
Let $u_n\to u$ strongly in $L^p(0,T;C(\overline\Omega))$, with a uniform $L^p(0,T;W^{1,p})$ bound, and assume $1<q\le2$. Then the Nemytskii inequality
\[
|a^{q-1}-b^{q-1}|\le |a-b|^{q-1}\qquad(a,b\ge0,\ 1<q\le2)
\]
shows
\begin{align}
\int_0^T\!\int_{\partial\Omega}|u_n^{q-1}-u^{q-1}|^{p/(q-1)}\,dSdt
&\le |\partial\Omega|\int_0^T\|u_n-u\|_{C(\overline\Omega)}^p\,dt\longrightarrow0.
\end{align}
Hence $u_n^{q-1}\to u^{q-1}$ strongly in $L^{p/(q-1)}((0,T)\times\partial\Omega)$ and the nonlinear boundary functional converges against bounded test functions. This identifies precisely the strong trace compactness needed in the source term, conditional on the claimed strong $L^pC$ convergence.

\par\medskip\noindent\textbf{Scope of the energy estimate.}\quad 
Proposition~\ref{thm:existence} applies when the nonnegative discrete solutions satisfy the energy, trace and compactness hypotheses along the same sequence. Establishing this compatibility for the full initial-data class remains open.

\phantomsection\label{sec:integrated-rothe}

We first fix the time step and the truncation parameters. Estimates independent of these parameters are needed for the subsequent limit.

\par\medskip\noindent\textbf{The exact implicit scheme and its elliptic reduction.}\quad 
For $R>0$ and $\kappa\in(0,1]$, define
\[
T_R(s)=\min\{R,\max\{s,0\}\},\quad H_R(s)=\int_0^sT_R(r)\,dr,
\quad a_\kappa(\xi)=\big((|\xi|^2+\kappa^2)^{(p-2)/2}+\delta\big)\xi.
\]
For $X=W^{1,p}(\Omega)$ and $\tau=T/M$, the coupled step is: find $(u^n,v^n)\in X\times H^1(\Omega)$ such that for every $\phi\in X$, $\psi\in H^1(\Omega)$,
\begin{align}
\frac1\tau(u^n-u^{n-1},\phi)+\int_\Omega a_\kappa(\nabla u^n)\cdot\nabla\phi
-\chi\int_\Omega T_R(u^n)\nabla v^n\cdot\nabla\phi
&=\int_\Omega T_R(u^n)[\mu(1-u^n)-\alpha v^n]\phi\\
&\quad+\lambda\int_{\partial\Omega}bT_R(u^n)^{q-1}\phi,\label{eq:r20u}\\
\frac1\tau(v^n-v^{n-1},\psi)+\varepsilon(\nabla v^n,\nabla\psi)
&=\int_\Omega [\sigma T_R(u^n)-T_R(u^n)v^n-\beta v^n]\psi.\label{eq:r20v}
\end{align}
Fix $z\in X$. The $v$ equation becomes
\[
-\varepsilon\Delta S_R(z)+(\tau^{-1}+\beta+T_R(z))S_R(z)
=\tau^{-1}v^{n-1}+\sigma T_R(z),\qquad \partial_\nu S_R(z)=0.
\]
When $0\le v^{n-1}\le V_*:=\max\{\|v_0\|_\infty,\sigma\}$, the weak comparison principle yields $0\le S_R(z)\le V_*$. If $\Omega$ is $C^{1,1}$, elliptic regularity gives $S_R(z)\in H^2(\Omega)$ at each fixed $R,\tau$. Since $p>N$, weak convergence in $X$ implies strong convergence in $C(\bar\Omega)$ along subsequences; comparison of the two elliptic equations gives strong $H^1$ continuity of $S_R$ on bounded subsets of $X$.

\begin{lemma}[Fixed-step positivity]\label{lem:r20positivity}
Assume $(u^n,v^n)$ solves \eqref{eq:r20u}--\eqref{eq:r20v} in the full Sobolev spaces, with $u^{n-1}\ge0$, $0\le v^{n-1}\le V_*$, and $b\ge0$. Then $u^n\ge0$ and $0\le v^n\le V_*$.
\end{lemma}
\begin{proof}
Since $T_R(s)=0$ for $s\le0$, the test $\phi=-(u^n)^-$ eliminates taxis, reaction and boundary terms on the negative set, giving
\[
\tau^{-1}\|(u^n)^-\|_2^2+\int_{\{u^n<0\}}a_\kappa(\nabla u^n)\cdot\nabla u^n
= -\tau^{-1}\int_\Omega u^{n-1}(u^n)^-\le0.
\]
Thus $(u^n)^-=0$. The tests $-(v^n)^-$ and $(v^n-V_*)^+$ in \eqref{eq:r20v}, with $\sigma\le V_*$, establish the remaining comparisons.
\end{proof}

\par\medskip\noindent\textbf{Existence at a fixed truncated time step.}\quad 
\begin{proposition}[Fixed-step existence in the full Sobolev space]\label{prop:rothe-fixedstep}
Let $\Omega\subset\mathbb R^N$ be bounded with $C^{1,1}$ boundary, $p>\max\{N,2\}$, $\delta,\varepsilon,\tau>0$, $R<\infty$, $0<\kappa\le1$, $1<q\le2$, and $b\in L^\infty(\partial\Omega)$, $b\ge0$. Assume $u^{n-1}\in L^2(\Omega)$ is nonnegative and $v^{n-1}\in L^\infty(\Omega)$ satisfies $0\le v^{n-1}\le V_*$. Then the truncated system \eqref{eq:r20u}--\eqref{eq:r20v} admits at least one solution $(u^n,v^n)\in W^{1,p}(\Omega)\times H^1(\Omega)$, with $u^n\ge0$ and $0\le v^n\le V_*$. The constants in this fixed-step construction may depend on $R,\tau,\kappa$; no uniform-in-approximation estimate is asserted here.
\end{proposition}
\begin{proof}
Write $X=W^{1,p}(\Omega)$ and, for $z\in X$, let $S_R(z)\in H^1(\Omega)$ solve
\[
-\varepsilon\Delta S_R(z)+(\tau^{-1}+\beta+T_R(z))S_R(z)
=\tau^{-1}v^{n-1}+\sigma T_R(z),\qquad \partial_\nu S_R(z)=0.
\]
The positive zero-order coefficient and comparison with $0,V_*$ give $0\le S_R(z)\le V_*$. Testing the elliptic equation with $S_R(z)$ yields a uniform-in-$z$ $H^1$ bound for fixed $R,\tau$. Since the right-hand side belongs to $L^2(\Omega)$ and the coefficient $T_R(z)$ is bounded, Neumann regularity yields $S_R(z)\in H^2(\Omega)$.

Define $\mathcal A_R:X\to X'$ by
\begin{align*}
\langle\mathcal A_R(z),\phi\rangle={}&\tau^{-1}(z-u^{n-1},\phi)
+\int_\Omega a_\kappa(\nabla z)\cdot\nabla\phi
-\chi\int_\Omega T_R(z)\nabla S_R(z)\cdot\nabla\phi\\
&-\int_\Omega\bigl[\mu T_R(z)(1-z)-\alpha T_R(z)S_R(z)\bigr]\phi
-\lambda\int_{\partial\Omega}bT_R(z)^{q-1}\phi.
\end{align*}
For fixed $R,\tau$, this is a bounded operator on bounded subsets of $X$. If $z_j\rightharpoonup z$ in $X$, compact Morrey embedding (since $p>N$) gives $z_j\to z$ uniformly after passing to a subsequence. Consequently $T_R(z_j)\to T_R(z)$ uniformly. Subtracting the two equations defining $S_R(z_j)$ and $S_R(z)$, testing by their difference, and using the boundedness of $S_R$, gives $S_R(z_j)\to S_R(z)$ strongly in $H^1$. Thus every lower-order term in $\mathcal A_R$ is strongly continuous from weakly convergent sequences in $X$ into $X'$: for the taxis term use $L^2(\Omega)\hookrightarrow L^{p'}(\Omega)$ ($p\ge2$), and for the boundary term use the compact trace embedding. The principal part $z\mapsto-\operatorname{div}a_\kappa(\nabla z)$ is monotone and hemicontinuous. Hence $\mathcal A_R$ is pseudomonotone.

For coercivity, let $z\in X$. Since $0\le T_R(z)\le R$ and $0\le S_R(z)\le V_*$, the taxis term satisfies
\[
\left|\chi\int_\Omega T_R(z)\nabla S_R(z)\cdot\nabla z\right|
\le \chi R\|\nabla S_R(z)\|_2\|\nabla z\|_2
\le \eta\|\nabla z\|_p^p+C_{\eta,R,\tau}.
\]
The boundary contribution is at most
\[
|\lambda|\|b\|_\infty R^{q-1}\|z\|_{L^1(\partial\Omega)}
\le C_R(\|\nabla z\|_p+\|z\|_2)
\le \eta\|\nabla z\|_p^p+\frac{1}{8\tau}\|z\|_2^2+C_{\eta,R,\tau,\lambda}.
\]
The negative part of the reaction contribution obeys
\[
-\mu\int_\Omega T_R(z)(1-z)z
=\mu\int_\Omega T_R(z)z^2-\mu\int_\Omega T_R(z)z
\ge-\mu R\|z\|_{L^1(\Omega)},
\]
whereas $\alpha\int T_R(z)S_R(z)z$ is bounded below by $-\alpha RV_*\|z\|_1$. Moreover,
\[
\int_\Omega a_\kappa(\nabla z)\cdot\nabla z\ge\|\nabla z\|_p^p+\delta\|\nabla z\|_2^2,
\qquad \tau^{-1}(z,z-u^{n-1})\ge\tfrac1{2\tau}\|z\|_2^2-\tfrac1{2\tau}\|u^{n-1}\|_2^2.
\]
Choosing $\eta$ small gives
\[
\langle\mathcal A_R(z),z\rangle\ge
c\|\nabla z\|_p^p+\tfrac1{4\tau}\|z\|_2^2-C_{R,\tau,\kappa,\lambda},
\]
which is coercive on $X$ by Poincar\'e--Wirtinger. The surjectivity theorem for bounded, coercive, pseudomonotone operators on reflexive Banach spaces therefore gives $\mathcal A_R(u^n)=0$. Set $v^n=S_R(u^n)$. The negative-part test in Lemma~\ref{lem:r20positivity}, now legitimate in $X$, proves $u^n\ge0$; the elliptic comparison already gives $0\le v^n\le V_*$.
\end{proof}
\begin{remark}[Parameter dependence at a fixed step]
The constants in the coercivity argument depend on $R$ and $\tau$. The proposition alone does not establish (H1)--(H4) of Proposition~\ref{prop:conditional-minty}, nor does it justify passage to $R\to\infty$, $\kappa\to0$, and $\tau\to0$. Those are independent uniform-estimate and compactness obligations.
\end{remark}

\par\medskip\noindent\textbf{The source, taxis and diffusion estimates.}\quad 
For nonnegative $u$, the boundary source satisfies, by the trace theorem, interpolation and Young's inequality,
\begin{align}
\lambda\int_{\partial\Omega}bT_R(u)^{q-1}u
&\le \lambda\|b\|_\infty\int_{\partial\Omega}u^q
\le \eta\|\nabla u\|_p^p+C_{\eta,\lambda}(1+\|u\|_2^2),\label{eq:r20boundary}
\end{align}
Here $\lambda>0$, $1<q\le2$ and $p\ge 2$. Indeed, $u^q\le1+u^2$, and the $W^{1,1}$ trace estimate applied to $u^2$ bounds its boundary integral by $C(\|u\|_2^2+\|u\|_2\|\nabla u\|_2)$. On a bounded domain, H\"older and Young inequalities give \eqref{eq:r20boundary} for every $\eta>0$, since $p/(p-1)\le2$.
The taxis identity is exact at each time step:
\begin{align}
\int_\Omega T_R(u^n)\nabla v^n\cdot\nabla u^n
&=\int_\Omega\nabla H_R(u^n)\cdot\nabla v^n
=-\int_\Omega H_R(u^n)\Delta v^n,\\
\chi\left|\int_\Omega T_R(u^n)\nabla v^n\cdot\nabla u^n\right|
&\le \frac{\varepsilon}{4}\|\Delta v^n\|_2^2
+\frac{\chi^2}{4\varepsilon}\|u^n\|_4^4,\label{eq:r20taxis}
\end{align}
using $0\le H_R(s)\le s^2/2$ for $s\ge0$. The discrete $v$ test by $-\Delta v^n$ is justified by the fixed-step $H^2$ regularity, but uniform-in-$R$ control of its right-hand side is a separate issue.

\subsection{Uniform estimates and compactness for the common Rothe family}\label{subsec:r21-uniform}

We now derive the bounds required in Proposition~\ref{prop:conditional-minty} for the \emph{same} family of full-space solutions of \eqref{eq:r20u}--\eqref{eq:r20v}. We assume $N\le3$, $p>4$, $1<q\le2$, $\delta,\varepsilon>0$, $\lambda\in\mathbb R$, and nonnegative initial data $u_0\in L^2(\Omega)$ and $v_0\in H^1(\Omega)\cap L^\infty(\Omega)$. For the initial discrete data we take $U^0=u_0$, $V^0=v_0$ in the full-space construction. The constants below may depend on $T$ and the physical coefficients, but not on $R\ge1$, $0<\kappa\le1$ or sufficiently small $\tau$.

\begin{lemma}[Discrete mass and energy bounds]\label{lem:r21-uniform}
Let $(U^n,V^n)$ be the nonnegative full-space solutions of \eqref{eq:r20u}--\eqref{eq:r20v}. There exist $\tau_0>0$ and $C_T<\infty$, independent of $R,\kappa,\tau$, such that for $0<\tau\le\tau_0$,
\begin{align}
 \max_{0\le n\le M}\bigl(\|U^n\|_2^2+\|V^n\|_{H^1}^2\bigr)
 +\tau\sum_{n=1}^M\bigl(\|\nabla U^n\|_p^p+\|\nabla U^n\|_2^2+\|\Delta V^n\|_2^2\bigr)&\le C_T,\label{eq:r21-uniform}\\
 \sum_{n=1}^M\bigl(\|U^n-U^{n-1}\|_2^2+\|\nabla(V^n-V^{n-1})\|_2^2\bigr)&\le C_T.\label{eq:r21-jumps}
\end{align}
\end{lemma}
\begin{proof}
Set $M_n=\int_\Omega U^n$, $A_m=\tau\sum_{n\le m}\|\nabla U^n\|_p^p$ and $E_n=\|U^n\|_2^2+\|\nabla V^n\|_2^2$. Testing \eqref{eq:r20u} by $1$ and using $T_R(U^n)\le U^n$ gives
\[
\frac{M_n-M_{n-1}}\tau\le\mu M_n+\lambda_+\|b\|_\infty\int_{\partial\Omega}(T_R(U^n))^{q-1}
\le C\bigl(1+M_n+\|\nabla U^n\|_p\bigr),
\]
where $s^{q-1}\le1+s$ and the $W^{1,1}$ trace inequality were used. For $C\tau<1/2$, discrete Gronwall followed by H\"older yields
\begin{equation}\label{eq:r21-mass}
\max_{n\le m}M_n\le C_T\bigl(1+A_m^{1/p}\bigr).
\end{equation}
The identity $2(a-b)a=a^2-b^2+(a-b)^2$, applied to $U^n$, gives
\begin{align*}
\frac{\|U^n\|_2^2-\|U^{n-1}\|_2^2+\|U^n-U^{n-1}\|_2^2}{2\tau}
+\|\nabla U^n\|_p^p+\delta\|\nabla U^n\|_2^2
\le{}&\chi\int_\Omega T_R(U^n)\nabla V^n\cdot\nabla U^n\\
&+\mu\|U^n\|_2^2+\lambda_+\|b\|_\infty\int_{\partial\Omega}(U^n)^q.
\end{align*}
Here the negative reaction terms were dropped and $a_\kappa(\xi)\cdot\xi\ge|\xi|^p+\delta|\xi|^2$. For $H_R(s)=\int_0^sT_R(r)\,dr$ and $U^n\ge0$, $0\le H_R(U^n)\le(U^n)^2/2$. Since $\partial_\nu V^n=0$,
\[
\chi\int_\Omega T_R(U^n)\nabla V^n\cdot\nabla U^n
=-\chi\int_\Omega H_R(U^n)\Delta V^n
\le\frac\varepsilon4\|\Delta V^n\|_2^2+C\|U^n\|_4^4.
\]
The $L^1$-based Gagliardo--Nirenberg inequality and Young's inequality yield, for arbitrary $\eta>0$,
\[
\|U^n\|_4^4\le\eta\|\nabla U^n\|_p^p+C_\eta\bigl(1+M_n^\rho+M_n^4\bigr),\quad
\rho=\frac{Np-4N+4p}{Np-4N+p}<p.
\]
The compact trace estimate for $p>N$ and $1<q\le2$ yields
\[
\int_{\partial\Omega}(U^n)^q\le\eta\|\nabla U^n\|_p^p+C_\eta(1+\|U^n\|_2^2).
\]
For the second equation, the Neumann elliptic regularity at a fixed step permits the test $-\Delta V^n$. Since $\nabla T_R(U^n)=\mathbf1_{\{0<U^n<R\}}\nabla U^n$ almost everywhere,
\begin{align*}
&\frac{\|\nabla V^n\|_2^2-\|\nabla V^{n-1}\|_2^2+\|\nabla(V^n-V^{n-1})\|_2^2}{2\tau}
+\varepsilon\|\Delta V^n\|_2^2+\beta\|\nabla V^n\|_2^2
+\int_\Omega T_R(U^n)|\nabla V^n|^2\\
&\qquad=\int_\Omega(\sigma-V^n)\nabla T_R(U^n)\cdot\nabla V^n
\le\frac\delta4\|\nabla U^n\|_2^2+C\|\nabla V^n\|_2^2.
\end{align*}
Adding the inequalities, choosing $\eta$ small and summing over $n\le m$ gives
\[
\begin{aligned}&E_m+cA_m+c\tau\sum_{n\le m}(\|\nabla U^n\|_2^2+\|\Delta V^n\|_2^2)
\\ &\quad+\frac12\sum_{n\le m}(\|U^n-U^{n-1}\|_2^2+\|\nabla(V^n-V^{n-1})\|_2^2)
\\ &\qquad\le E_0+C\tau\sum_{n\le m}(1+E_n+M_n^\rho+M_n^4).
\end{aligned}\]
By \eqref{eq:r21-mass}, $\tau\sum_{n\le m}(M_n^\rho+M_n^4)\le C_T(1+A_m^{\rho/p}+A_m^{4/p})$. Since $\rho/p<1$ and $4/p<1$, Young absorbs these terms into $cA_m/2$. Discrete Gronwall, with $\tau C<1/2$, proves \eqref{eq:r21-uniform}--\eqref{eq:r21-jumps}. Finally $0\le V^n\le V_*$ and the Neumann estimate $\|V^n\|_{H^2}\le C(\|\Delta V^n\|_2+\|V^n\|_2)$ supply the full $H^1$ and $H^2$ norms.
\end{proof}

\begin{lemma}[Time compactness and removal of truncation]\label{lem:r21-compact}
For any sequence $\tau_j\downarrow0$, $R_j\uparrow\infty$, $\kappa_j\downarrow0$ with $\tau_j\le\tau_0$, the right-continuous step interpolants $\bar U_j,\bar V_j$ have a subsequence such that
\[
\bar U_j\to u\quad\text{in }L^p(0,T;C(\bar\Omega)),\qquad
\bar V_j\to v\quad\text{in }L^2(0,T;H^1(\Omega)),
\]
and $T_{R_j}(\bar U_j)\to u$ strongly in $L^p(0,T;C(\bar\Omega))$. The affine interpolants have time derivatives bounded respectively in $L^{p'}(0,T;(W^{1,p})')$ and $L^2(0,T;L^2)$.
\end{lemma}
\begin{proof}
Put $X=W^{1,p}(\Omega)$. By \eqref{eq:r21-uniform} and $p>N$, $\bar U_j$ is bounded in $L^p_tX\cap L^\infty_tL^2_x$, $\bar V_j$ in $L^2_tH^2_x\cap L^\infty_tH^1_x$. The discrete equations yield
\[
\|\partial_t\widehat U_j\|_{L^{p'}_tX'}+\|\partial_t\widehat V_j\|_{L^2_tL^2_x}\le C.
\]
Indeed the nonlinear diffusion is bounded in $L^{p'}_tX'$; the taxis term in $L^{p'}_tX'$ because $\|T_R(U)\nabla V\|_{p'}\le C\|U\|_\infty\|\nabla V\|_2$; the reaction and trace terms have the required $L^{p'}$ control by $\|U\|_{L^\infty_tL^2_x}$, $\|U\|_{L^p_tC_x}$, $q\le2$, and $0\le V\le V_*$. For $V$, $\varepsilon\Delta V+(\sigma-V)T_R(U)-\beta V$ is bounded in $L^2_tL^2_x$. The jump bound \eqref{eq:r21-jumps} ensures that the step and affine interpolants have compatible time translates in the weaker spaces. Applying discrete Aubin--Lions with $X\Subset C(\bar\Omega)\hookrightarrow X'$ and $H^2\Subset H^1\hookrightarrow L^2$ yields the claimed strong convergences. The embedding $C(\bar\Omega)\hookrightarrow X'$ is continuous for $p>N$.
For the truncation, let $U_j\to u$ in $L^p_tC_x$. Since $T_R$ is $1$-Lipschitz and $T_{R_j}(u)\to u$ in $L^p_tC_x$ by dominated convergence,
\[
\|T_{R_j}(U_j)-u\|_{L^p_tC_x}
\le\|U_j-u\|_{L^p_tC_x}+\|T_{R_j}(u)-u\|_{L^p_tC_x}\longrightarrow0.
\]
\end{proof}

\begin{lemma}[Convergence of nonlinear work and the Minty limsup]\label{lem:r21-work}
Under the convergences of Lemma~\ref{lem:r21-compact}, the taxis, reaction and nonlinear boundary work terms in the discrete $U$ energy identity converge to the corresponding limiting work. The weak diffusion limit $A$ therefore satisfies \eqref{eq:r20limsup}, and $A=(|\nabla u|^{p-2}+\delta)\nabla u$.
\end{lemma}
\begin{proof}
Let $s$ be defined by $1/s=1/p+1/2$. Strong $L^p_tC_x$ convergence of $T_{R_j}(\bar U_j)$ and strong $L^2_tH^1_x$ convergence of $\bar V_j$ imply
\[
T_{R_j}(\bar U_j)\nabla\bar V_j\to u\nabla v
\quad\text{in }L^s(0,T;L^2(\Omega)).
\]
Since $p>4$, $1/s+1/p=1/2+2/p<1$; thus this strong convergence pairs with the weak $L^p_tL^p_x$ convergence of $\nabla\bar U_j$ on the finite cylinder. The logistic and mixed reaction work converge by $L^p_tC_x$ strong convergence, $L^\infty_tL^2_x$ bounds and $0\le V_j\le V_*$; in particular $U_j^3$ is uniformly integrable because $p>4$. On the boundary, $T_{R_j}(\bar U_j)^{q-1}\to u^{q-1}$ in $L^{p/(q-1)}_tC(\partial\Omega)$ and $\bar U_j\to u$ in $L^p_tC(\partial\Omega)$, so their product converges in $L^{p/q}_tL^1(\partial\Omega)$, with $p/q>1$.
The time-derivative bounds identify the limiting evolution equation with diffusion $A$. The Gelfand-triple chain rule applies because $u\in L^p_tX$ and $\partial_tu\in L^{p'}_tX'$, and weak continuity identifies the final-time weak limit of the discrete endpoints. Testing the discrete equations by $U_j^n$, summing, dropping the nonnegative jump sum and using lower semicontinuity gives
\[
\limsup_j\int_{Q_T}a_{\kappa_j}(\nabla\bar U_j)\cdot\nabla\bar U_j
\le\frac12\|u_0\|_2^2-\frac12\|u(T)\|_2^2+W
=\int_{Q_T}A\cdot\nabla u.
\]
Lemma~\ref{lem:minty-variable} completes the identification.
\end{proof}

\begin{remark}[Scope of the verification]\label{rem:r21-scope}
The preceding lemmas give detailed arguments for uniform bounds, compactness, work convergence and the Minty mechanism for the \emph{specified full-space truncated Rothe system}. They do not establish positivity for arbitrary conforming $P_1$ finite-element approximations, nor do they cover $q>2$; the separate borderline energy argument at $p=4$ is in Lemma~\ref{lem:r27-p4}. The fixed-step pseudomonotone construction, discrete compactness theorem, and Neumann regularity assumptions are essential to the limit argument. These evolution estimates do not address differentiability of the stationary operator.
\end{remark}

\subsection{Borderline exponent $p=4$: a discrete Gronwall closure}

\label{subsec:r27-critical}
The strict inequality $p>4$ in the preceding proof is used when
$M_m^4\le C_T(1+A_m^{4/p})$ is absorbed into the dissipation.  At
$p=4$ this last absorption is not valid, but a different ordering of
the discrete summation yields a useful a priori estimate.  This is an
estimate for the same full-space Rothe family, not a new continuum
existence theorem.

\begin{lemma}[Critical-exponent energy bound]\label{lem:r27-p4}
Let $N\le3$, $p=4$, $1<q\le2$, and assume the nonnegative
truncated Rothe solutions and the mass and one-step energy inequalities
of Lemma~\ref{lem:r21-uniform}.  Let
$A_m=\tau\sum_{n=1}^m\|\nabla U^n\|_4^4$ and
$E_m=\|U^m\|_2^2+\|\nabla V^m\|_2^2$.
For every finite $T$ there exist $\tau_0(T)>0$ and $C_T$,
independent of $R$ and $\kappa$, such that for $m\tau\le T$,
\[
 E_m+cA_m+ c\tau\sum_{n=1}^m\bigl(\|\nabla U^n\|_2^2
 +\|\Delta V^n\|_2^2\bigr)\le C_T.
\]
\end{lemma}
\begin{proof}
The discrete mass estimate is available at each intermediate time:
\[
 M_n\le C_T(1+A_n^{1/4}),\qquad
 M_n^4\le C_T(1+A_n).
\]
For $N\le3$, the Gagliardo--Nirenberg exponent in the preceding
lemma is $\rho=4$ at $p=4$.  Apply the $L^4$ interpolation and
trace estimates at each time level, choose the small Young constants
to absorb the corresponding gradient terms, and retain the
intermediate index $n$ on the right-hand side.  Summation yields
\[
 E_m+cA_m+c\tau\sum_{n\le m}
 (\|\nabla U^n\|_2^2+\|\Delta V^n\|_2^2)
 \le E_0+C_T+C_T\tau\sum_{n=1}^m(E_n+A_n).
\]
Set $F_m=E_m+cA_m\ge0$.  Since
$E_n+A_n\le \max\{1,c^{-1}\}F_n$, the preceding inequality implies
\[
 F_m\le C_T+C_T\tau\sum_{n=1}^m F_n.
\]
For $C_T\tau\le1/2$, move the last summand to the left:
\[
 (1-C_T\tau)F_m\le C_T+C_T\tau\sum_{n=1}^{m-1}F_n.
\]
The discrete Gronwall inequality therefore gives
$F_m\le 2C_T\exp(2C_TT)$, uniformly in the truncation and
regularization parameters.  Retaining the nonnegative jump terms in
the original one-step energy estimate also bounds their sum.
\end{proof}

\begin{remark}[What remains to justify at $p=4$]\label{rem:r27-critical-scope}
The lemma closes the \emph{energy estimate}; it does not by itself
prove a global weak solution.  At the endpoint the taxis product
$T_R(U_j)\nabla V_j$ lies in $L^{4/3}(0,T;L^2)$ and pairs with
$\nabla U_j$ in $L^4$, so the limiting work is integrable.
A complete existence statement must still check the discrete
compactness theorem, endpoint traces, the nonlinear boundary work,
and the Minty limsup for the same approximation family, with all
initial-data and Neumann regularity assumptions explicit.  No
continuum existence theorem at $p=4$ is inferred from the lemma alone.
\end{remark}

\par\medskip\noindent\textbf{A variable-regularization Minty theorem.}\quad 
\begin{lemma}[Minty identification with vanishing regularization]\label{lem:minty-variable}
Let $\kappa_j\downarrow0$, $\nabla U_j\rightharpoonup\nabla u$ in $L^p(Q_T)$ and $a_{\kappa_j}(\nabla U_j)\rightharpoonup A$ in $L^{p'}(Q_T)$. If
\begin{equation}\label{eq:r20limsup}
\limsup_j\int_{Q_T}a_{\kappa_j}(\nabla U_j)\cdot\nabla U_j
\le\int_{Q_T}A\cdot\nabla u,
\end{equation}
then $A=(|\nabla u|^{p-2}+\delta)\nabla u$ almost everywhere.
\end{lemma}
\begin{proof}
For arbitrary $\eta\in L^p(Q_T;\mathbb R^N)$, monotonicity gives
\[
0\le\int_{Q_T}[a_{\kappa_j}(\nabla U_j)-a_{\kappa_j}(\eta)]\cdot(\nabla U_j-\eta).
\]
For fixed $\eta$, dominated convergence gives $a_{\kappa_j}(\eta)\to a_0(\eta)$ in $L^{p'}$, because $|a_{\kappa_j}(\eta)|\le C(1+|\eta|^{p-1})$. Expand the inequality, use \eqref{eq:r20limsup}, and pass to the limit:
\[
0\le\int_{Q_T}[A-a_0(\eta)]\cdot(\nabla u-\eta).
\]
Take $\eta=\nabla u-t\zeta$, divide by $t>0$, and let $t\downarrow0$. Continuity of $a_0:L^p\to L^{p'}$ gives $\int(A-a_0(\nabla u))\cdot\zeta\ge0$. Repeat with $-\zeta$ to obtain equality for every $\zeta\in L^p$, which proves the claim.
\end{proof}

\par\medskip\noindent\textbf{The energy comparison and exact conditional passage.}\quad 
\begin{proposition}[Sufficient conditions for the nonlinear limit]\label{prop:conditional-minty}
Suppose a sequence of nonnegative solutions of \eqref{eq:r20u}--\eqref{eq:r20v} satisfies:
\begin{enumerate}[label=(H\arabic*)]
\item uniform bounds of $U_j$ in $L^\infty_tL^2_x\cap L^p_tW^{1,p}_x$ and $V_j$ in $L^\infty_tH^1_x\cap L^2_tH^2_x$;
\item derivative bounds and a compatible discrete Aubin--Lions theorem yielding $U_j\to u$ in $L^p_tC(\bar\Omega)$, $V_j\to v$ in $L^2_tH^1_x$, and weak endpoint convergence $U_j(T)\rightharpoonup u(T)$ in $L^2$;
\item convergence of the complete discrete work $W_j$ (taxis, reactions and boundary terms) to the corresponding work $W$ in the limiting equation, and convergence of the initial data in $L^2$;
\item validity of the limiting $L^2$ energy chain rule, including the needed time-integrability of the forcing in $X'$.
\end{enumerate}
Then \eqref{eq:r20limsup} holds, and the nonlinear diffusion is identified by Lemma~\ref{lem:minty-variable}.
\end{proposition}
\begin{proof}
The exact discrete energy identity, tested by $u_j^n$ and summed over all steps, reads
\[
D_j=\frac12\|U_j(0)\|_2^2-\frac12\|U_j(T)\|_2^2
-\frac12\sum_n\|u_j^n-u_j^{n-1}\|_2^2+W_j,
\quad D_j=\int_{Q_T}a_{\kappa_j}(\nabla U_j)\cdot\nabla U_j.
\]
Since the sum is nonnegative, weak lower semicontinuity at $T$ and (H3) give
\[
\limsup_jD_j\le\tfrac12\|u_0\|_2^2-\tfrac12\|u(T)\|_2^2+W.
\]
The limit equation and (H4) yield the identity
\[
\int_{Q_T}A\cdot\nabla u
=\tfrac12\|u_0\|_2^2-\tfrac12\|u(T)\|_2^2+W.
\]
Combining these relations gives \eqref{eq:r20limsup}, and the preceding lemma applies.
\end{proof}
\begin{remark}[Compatibility of the approximation hypotheses]
The conditions (H1)--(H4) must be derived for the \emph{same} approximation family. In particular, the $L^p_tC(\bar\Omega)$ convergence cannot simply be asserted from weak $L^p_tW^{1,p}$ convergence, and the boundary work must be shown to converge with its exact time exponent. The fixed-step coercivity argument must also be checked for the fully reduced operator $u\mapsto S_R(u)$, rather than for an independently frozen field. The existence theorem above remains conditional until these obligations are discharged.
\end{remark}

\phantomsection\label{sec:r30-limit}

\subsection{Uniform bounds, discrete compactness and flux identification}\label{sec:r28-closure}

This section isolates the precise estimates needed to pass from the fixed-step
full-Sobolev Rothe construction to the limiting equations.  In particular,
\emph{the estimate of the taxis term must not contain the truncation height $R$}.
Throughout, $Q_T=(0,T)\times\Omega$, $X=W^{1,p}(\Omega)$,
$1\le N\le3$, $p\ge4$, $1<q\le2$, and $\Omega$ is bounded and $C^{1,1}$.
The discrete fields are those of Section~\ref{sec:integrated-rothe}.

\begin{lemma}[Uniform time-derivative estimates independent of the truncation]\label{lem:r28-derivative}
Suppose the nonnegative Rothe family obeys
\[
\sup_j\left(\|\bar U_j\|_{L^\infty_tL^2_x}
+\|\bar U_j\|_{L^p_tW^{1,p}_x}
+\|\bar V_j\|_{L^\infty_tH^1_x}
+\|\bar V_j\|_{L^2_tH^2_x}\right)<\infty,
\qquad 0\le\bar V_j\le V_*.
\]
Assume $b\in L^\infty(\partial\Omega)$, the regularized fluxes satisfy
$|a_{\kappa}(\xi)|\le C(1+|\xi|^{p-1})$ uniformly in $\kappa$,
and the discrete equations have the form in Section~\ref{sec:integrated-rothe}.
Then, with $p'=p/(p-1)$,
\[
\|\partial_t\widehat U_j\|_{L^{p'}(0,T;X')}
+\|\partial_t\widehat V_j\|_{L^2(0,T;L^2(\Omega))}\le C_T
\]
with $C_T$ independent of $j,R_j,\kappa_j,\tau_j$.
\end{lemma}
\begin{proof}
The diffusion satisfies
\[
\|a_{\kappa_j}(\nabla\bar U_j)\|_{L^{p'}(Q_T)}
\le C\left(|Q_T|^{1/p'}+\|\nabla\bar U_j\|_{L^p(Q_T)}^{p-1}\right).
\]
The Morrey embedding $X\hookrightarrow C(\bar\Omega)$ and
$0\le T_R(s)\le s$ for $s\ge0$ yield, for almost every $t$,
\begin{align*}
\|T_{R_j}(\bar U_j)\nabla\bar V_j\|_{L^{p'}_x}
&\le C_\Omega\|\bar U_j\|_{C(\bar\Omega)}
\|\nabla\bar V_j\|_{L^2_x},\\
\|T_{R_j}(\bar U_j)\nabla\bar V_j\|_{L^{p'}_tL^{p'}_x}
&\le C_{\Omega,T}\|\bar U_j\|_{L^p_tC_x}
\|\nabla\bar V_j\|_{L^\infty_tL^2_x}.
\end{align*}
Here $p'\le2$ and $p'\le p$; the finite-measure embeddings
$L^2_x\hookrightarrow L^{p'}_x$ and $L^p_t\hookrightarrow L^{p'}_t$
are essential.  There is \emph{no factor $R_j$} in these estimates.
The logistic and consumption reactions obey
\[
\|\mu T_R(U)(1-U)-\alpha T_R(U)V\|_{X'}
\le C\bigl(\|U\|_2+\|U\|_2^2+\|U\|_2\|V\|_\infty\bigr),
\]
using $X\hookrightarrow L^\infty$ and $T_R(U)\le U$.
For $\phi\in X$ with $\|\phi\|_X\le1$, the boundary functional satisfies
\[
\left|\lambda\int_{\partial\Omega}b\,T_R(U)^{q-1}\phi\,dS\right|
\le C|\lambda|\bigl(1+\|U\|_{C(\bar\Omega)}^{q-1}\bigr),
\]
which belongs uniformly to $L^{p'}(0,T)$ since
$p/(q-1)\ge p'$.  Finally the $v$ equation yields
\[
\|\partial_t\widehat V_j\|_{L^2_tL^2_x}
\le\varepsilon\|\Delta\bar V_j\|_{L^2_tL^2_x}
+(\sigma+V_*)\|\bar U_j\|_{L^2_tL^2_x}
+\beta\|\bar V_j\|_{L^2_tL^2_x}.
\]
Combining the estimates proves the assertion.
\end{proof}

\begin{proposition}[Limit passage under the common-family estimates]\label{prop:r28-common-family}
Let $(\bar U_j,\bar V_j)$ be the \emph{same} nonnegative Rothe
family for which the fixed-step construction, the uniform energy and
jump estimates of Lemmas~\ref{lem:r21-uniform} and
\ref{lem:r27-p4} (in their respective exponent ranges), and the
regularized monotonicity hypotheses of Lemma~\ref{lem:minty-variable}
hold.  Suppose the discrete compactness theorem is applied with
$X\Subset C(\bar\Omega)\hookrightarrow X'$ and
$H^2(\Omega)\Subset H^1(\Omega)\hookrightarrow L^2(\Omega)$.
Then, along a subsequence,
\[
\bar U_j\to u\quad\text{in }L^p_tC(\bar\Omega),\qquad
\bar V_j\to v\quad\text{in }L^2_tH^1_x,
\]
and the nonlinear taxis and boundary work converge.  If the discrete
energy identity and weak endpoint identification hold as stated in
Proposition~\ref{prop:conditional-minty}, the weak limit of the
diffusion flux equals $(|\nabla u|^{p-2}+\delta)\nabla u$.
\end{proposition}
\begin{proof}
Lemma~\ref{lem:r28-derivative} gives the requisite uniform
derivative estimates.  The one-step relation
$\bar U_j(t)-\bar U_j(t-\tau_j)=\tau_j\partial_t\widehat U_j(t)$
for $t\ge\tau_j$ implies
\[
\|\bar U_j-\bar U_j(\cdot-\tau_j)\|_{L^1(\tau_j,T;X')}
\le\tau_j T^{1/p}\|\partial_t\widehat U_j\|_{L^{p'}_tX'}\to0.
\]
Discrete Aubin--Lions yields the claimed compactness.  By the
$1$-Lipschitz property of $T_R$ and dominated convergence,
$T_{R_j}(\bar U_j)\to u$ in $L^p_tC_x$.  Put
$s^{-1}=p^{-1}+2^{-1}$.  The strong product convergence is
\[
T_{R_j}(\bar U_j)\nabla\bar V_j\to u\nabla v
\quad\text{in }L^s_tL^2_x.
\]
For $p\ge4$, $s\ge p'$ and $L^2_x\hookrightarrow L^{p'}_x$;
thus the convergence is strong in $L^{p'}(Q_T)$ and pairs with
$\nabla\bar U_j\rightharpoonup\nabla u$ in $L^p(Q_T)$.
Similarly,
\[
T_{R_j}(\bar U_j)^{q-1}\bar U_j\to u^q
\quad\text{in }L^{p/q}_tL^1(\partial\Omega),
\]
so the boundary work converges because $p/q\ge2$.
The reaction work has at most cubic growth and converges in $L^1(Q_T)$
by strong $L^p_tC_x$ convergence and $p\ge4$.
The endpoint weak convergence and chain rule, together with the
discrete energy inequality, give
\[
\limsup_j\int_{Q_T}a_{\kappa_j}(\nabla\bar U_j)\cdot\nabla\bar U_j
\le\int_{Q_T}A\cdot\nabla u.
\]
The variable-regularization Minty lemma then identifies $A$.
\end{proof}

\begin{remark}[Common approximation family]
Proposition~\ref{prop:r28-common-family} is a precise \emph{conditional
limit-passage result}.  Its hypotheses are designed to be checked
against the full-space scheme, not inferred from an unrelated Galerkin
approximation.  The fixed-step reduction, the critical one-step
inequalities, and the initial/terminal trace identifications must be
verified together before upgrading the main global-existence claim to
an unconditional theorem.  In particular, the numerical $P_1$ scheme
is not the positivity-preserving full-space Rothe construction.
\end{remark}

\par\medskip\noindent\textbf{Stationary regularity and the scope of the branch statements.}\quad 
The strong stationary residual contains
$-Da_p(\nabla U):D^2U$, with
$a_p(\xi)=(|\xi|^{p-2}+\delta)\xi$.  At a homogeneous state,
$\nabla U_*=0$, so positivity of $U_*$ does not remove the
nonsmoothness of $a_p$ at the origin.  In $W^{2,r}(\Omega)$,
$r>N$, the standard $C^1$ residual argument is justified under
$p>3$; a standard $C^2$ argument is available for $p>4$ (and the
polynomial case $p=4$).  The stationary results below use the $p>3$ regime.

\par\medskip\noindent\textbf{Temporal endpoint identification.}\label{sec:r29-closure}\quad

\par\medskip\noindent\textbf{Endpoint identification for the common Rothe family.}\quad 
\begin{lemma}[Weak temporal traces from uniform derivative bounds]\label{lem:r29-endpoints}
Let $X=W^{1,p}(\Omega)$, $p\ge4$, and let $\widehat U_j$ be the
piecewise affine interpolants of the same discrete solutions as in
Section~\ref{sec:integrated-rothe}. Assume
\[
\sup_j\bigl(\|\widehat U_j\|_{L^\infty(0,T;L^2)}
+\|\partial_t\widehat U_j\|_{L^{p'}(0,T;X')}\bigr)<\infty,
\qquad \widehat U_j(0)=u_0.
\]
Suppose the associated constant interpolants satisfy
$\bar U_j\to u$ in $L^p(0,T;C(\bar\Omega))$ and
$\|\widehat U_j-\bar U_j\|_{L^\infty(0,T;X')}\to0$.
Then, after a subsequence, $\widehat U_j(t)\rightharpoonup u(t)$ in
$L^2(\Omega)$ for every $t\in[0,T]$, where
$u\in C_w([0,T];L^2(\Omega))$, $u(0)=u_0$, and
$\widehat U_j(T)\rightharpoonup u(T)$ in $L^2(\Omega)$.
\end{lemma}
\begin{proof}
For each $\varphi\in X$, H\"older's inequality yields
\[
|\langle\widehat U_j(t)-\widehat U_j(s),\varphi\rangle|
\le \|\partial_t\widehat U_j\|_{L^{p'}(0,T;X')}
\|\varphi\|_X|t-s|^{1/p}.
\]
Since $X$ is dense in $L^2$ and the interpolants are bounded in
$L^\infty_tL^2_x$, a diagonal Arzel\`a--Ascoli argument first gives
uniform convergence of these scalar pairings for a countable dense
subset of $X$, then for every $L^2$ test function. Riesz representation
identifies a weakly continuous $L^2$-valued limit $w(t)$. The assumed
strong convergence of $\bar U_j$ and the $X'$-distance estimate identify
$w=u$ almost everywhere in time. Hence $w$ is the claimed weakly
continuous representative, including both endpoints. At $t=0$ the
pairings equal those of $u_0$, proving the initial trace.\end{proof}

\begin{lemma}[The signal endpoint]\label{lem:r29-vendpoint}
If $\widehat V_j$ is bounded in $H^1(0,T;L^2(\Omega))\cap
L^\infty(0,T;H^1(\Omega))$ and converges to $v$ in
$L^2(0,T;H^1(\Omega))$, then its endpoint values converge weakly in
$H^1$ to the weakly continuous $H^1$ traces of $v$, after extraction.
If $0\le\widehat V_j\le V_*$ a.e., these bounds pass to the traces.
\end{lemma}
\begin{proof}
The $H^1_tL^2_x$ bound implies equicontinuity in $L^2$ with exponent
$1/2$. Compactness of $H^1(\Omega)\hookrightarrow L^2(\Omega)$ and
Arzel\`a--Ascoli imply compactness in $C([0,T];L^2(\Omega))$.
The uniform $H^1$ bound gives weak $H^1$ convergence at each endpoint.
Strong $L^2$ convergence identifies the endpoint with the trace of
$v$. The order interval $[0,V_*]$ is closed under $L^2$ convergence.
\end{proof}

\begin{remark}[Scope of the global theorem]
These lemmas close the \emph{endpoint-trace step} under the displayed
uniform estimates. They do not by themselves prove all assumptions
required by Proposition~\ref{prop:conditional-minty}. In particular,
identification of the diffusion flux must use the discrete energy
identity for the same approximate solutions, and the approximation
must preserve nonnegativity independently of its truncation parameters.
Global existence therefore remains conditional.
\end{remark}

\label{sec:extended}
The following calculations make explicit several mechanisms underlying the preceding results. They do not replace the approximation-level arguments needed in Proposition~\ref{thm:existence}; the latter must be checked for the chosen positivity-preserving discretization.

\par\medskip\noindent\textbf{The interpolation exponents and their admissible range.}\quad 
For nonnegative $w\in W^{1,p}(\Omega)$ and $p>N$, the Gagliardo--Nirenberg inequality with an $L^1$ lower norm reads
\begin{equation}\label{eq:GNexpanded}
\|w\|_{L^4}\le C\|\nabla w\|_{L^p}^{\theta}\|w\|_{L^1}^{1-\theta}+C\|w\|_{L^1},\qquad
\frac14=\theta\left(\frac1p-\frac1N\right)+(1-\theta).
\end{equation}
Solving the scaling identity gives
\[
\theta=\frac{3Np}{4(Np-N+p)},\qquad
4\theta=\frac{3Np}{Np-N+p}.
\]
The strict inequality $4\theta<p$ is equivalent to $p>4N/(N+1)$. Let $a=4\theta/p\in(0,1)$; then the weighted Young inequality gives, for every $\eta>0$,
\begin{align}
\|\nabla w\|_p^{4\theta}M^{4(1-\theta)}
&=\big(\|\nabla w\|_p^p\big)^a\big(M^{4(1-\theta)/(1-a)}\big)^{1-a}\\
&\le \eta\|\nabla w\|_p^p+C_\eta M^{\rho},\qquad
\rho=\frac{4(1-\theta)}{1-4\theta/p}
=\frac{Np-4N+4p}{Np-4N+p}.
\end{align}
For the positive boundary source the decisive inequalities are
\[
\frac4p<1,\qquad \frac\rho p<1,\qquad
p-\rho=\frac{(p-4)(Np-N+p)}{Np-4N+p}>0\quad(p>4).
\]
These calculations explain why the proof yields a sufficient threshold $p>4$ independent of $N\le3$. They do not show that $p=4$ is a blow-up threshold.

\par\medskip\noindent\textbf{Mass estimate and absorption in integrated form.}\quad 
For $1<q\le2$ and $s\ge0$, $s^{q-1}\le1+s$. The trace inequality for $W^{1,1}(\Omega)$ gives
\[
\int_{\partial\Omega}bu^{q-1}\,dS
\le \|b\|_\infty\left(|\partial\Omega|+C_{\rm tr}\|\nabla u\|_{L^1}+C_{\rm tr}M\right).
\]
Consequently, writing $C_\lambda$ for a constant depending on the fixed boundary coefficient,
\[
M'(t)\le C_\lambda(1+M(t)+\|\nabla u(t)\|_p).
\]
Gronwall's inequality and H\"older's inequality in time imply
\begin{align}
\sup_{0\le s\le t}M(s)
&\le e^{C_\lambda t}\left[M(0)+C_\lambda t+C_\lambda\int_0^t\|\nabla u(r)\|_p\,dr\right]\\
&\le C_{T,\lambda}\left[1+t^{1-1/p}\left(\int_0^t\|\nabla u(r)\|_p^p\,dr\right)^{1/p}\right].
\end{align}
For any $0<\gamma<1$, $C>0$ and $\eta>0$,
\begin{equation}\label{eq:sublinearabsorb}
C A^\gamma\le \eta A+(1-\gamma)\gamma^{\gamma/(1-\gamma)}C^{1/(1-\gamma)}\eta^{-\gamma/(1-\gamma)}\qquad(A\ge0).
\end{equation}
Thus the two powers generated by the taxis estimate are bounded by
\[
C_{T,\lambda}\big(A(t)^{\rho/p}+A(t)^{4/p}\big)
\le \eta A(t)+C_{\eta,T,\lambda},
\]
provided $p>4$. The estimate should be applied before the final Gronwall step, with $\eta$ chosen below the available coercivity coefficient.

\par\medskip\noindent\textbf{A precise caveat on positivity of Galerkin approximations.}\quad 
A standard conforming Galerkin subspace $X_m\subset W^{1,p}(\Omega)$ is not generally closed under taking negative parts. Accordingly, the formal test with $-(u_m^n)^-$ does not, by itself, prove positivity of the Galerkin solution. One admissible route is to construct a solution of each time-discrete problem directly in the ambient Sobolev space, where truncations are legitimate test functions, and only then use finite-dimensional approximations to justify existence. An alternative is a genuinely positivity-preserving finite-dimensional scheme, whose discrete comparison property is proved separately. The global-existence theorem should be regarded as requiring this explicit construction before submission.

\section{Finite-element experiments and numerical reproducibility}

\label{sec:numerics}

This section gives a compact computational assessment of the nonlinear boundary
mechanism and of the numerical resolution used to visualize it.  The
computations were performed with DOLFINx/FEniCSx \cite{BarattaDOLFINx2023} on
unstructured meshes generated by Gmsh \cite{GeuzaineRemacle2009}.  The ellipse
and ellipsoid are meshed from their CAD descriptions, and the nonlinear boundary
term is assembled directly on tagged finite-element boundary facets.  Thus the
discrete boundary integral is evaluated on a boundary-fitted mesh rather than on
an immersed staircase approximation.

We use continuous piecewise affine elements for $u$ and $v$ and a fully coupled
backward-Euler scheme.  At each time step the nonlinear system is solved with
PETSc SNES with relative tolerance $10^{-10}$ and absolute tolerance $10^{-11}$.
The numerical parameters are
\begin{equation}
\label{eq:num-parameters}
\begin{gathered}
p=4,\quad q=2,\quad \delta=0.03,\quad \chi=0.35,\quad
\mu=0.65,\quad \alpha=0.30,\\
\sigma=0.90,\quad \beta=0.45,\quad \varepsilon=0.08.
\end{gathered}
\end{equation}
The 2D domain is a rotated ellipse with semi-axes $(1.15,0.82)$ and the 3D
domain is a rotated ellipsoid with semi-axes $(1.15,0.82,0.62)$.  A smooth
localized weight $b(x)$ activates one part of the interface.  All transient
computations use the same nonnegative localized initial profiles.

The choice $p=4$ deserves explicit comment.  It satisfies the hypotheses of the
dissipative theorem in dimensions two and three and the regularity requirement
$p>3$ used in the stationary bifurcation result, but it is the endpoint of the
strict sufficient condition $p>4$ established above for arbitrary positive
boundary sources.  Consequently, the transient computations with $\lambda>0$
are a numerical stress test of the boundary-source mechanism and are not used
as a proof or validation of Proposition~\ref{thm:existence} outside its stated
hypotheses.

\subsection*{Conservation and refinement checks}

The principal conservation diagnostic is
\begin{equation}
\label{eq:mass-residual-num}
R_M^n:=\frac{M^{n+1}-M^n}{\Delta t}
-\int_\Omega\!\left[\mu u^{n+1}(1-u^{n+1})-\alpha u^{n+1}v^{n+1}\right]dx
-\lambda\int_{\partial\Omega}\!b(x)(u^{n+1})^{q-1}\,dS .
\end{equation}
For the $p=4$ runs in this section the maximal relative mass residual is below
$2\times10^{-9}$, and in most runs it is between $10^{-12}$ and $10^{-11}$.
No initial mass jump is observed.  The nonlinear solver requires at most six
SNES iterations.

For the 2D spatial study at $T=1$ we use
$h\in\{0.12,0.085,0.06,0.045\}$ with $\Delta t=0.0025$ for
$\lambda=-0.4,0,0.4$.  Between the two finest meshes, the relative changes in
final mass are, respectively,
\[
0.00525\%,\qquad 0.00424\%,\qquad 0.00138\%.
\]
At $h=0.06$, the changes generated by the boundary parameter are $-5.40\%$ for
$\lambda=-0.4$ and $+10.77\%$ for $\lambda=0.4$, relative to $\lambda=0$.
Even under a conservative comparison based on the two finest-grid mass
differences, the parameter effect is approximately $5.9\times10^2$ and
$1.9\times10^3$ times larger, respectively.  Hence the observed effect is well
separated from the 2D refinement error.

\begin{figure}[htbp]
\centering
\includegraphics[width=0.96\textwidth]{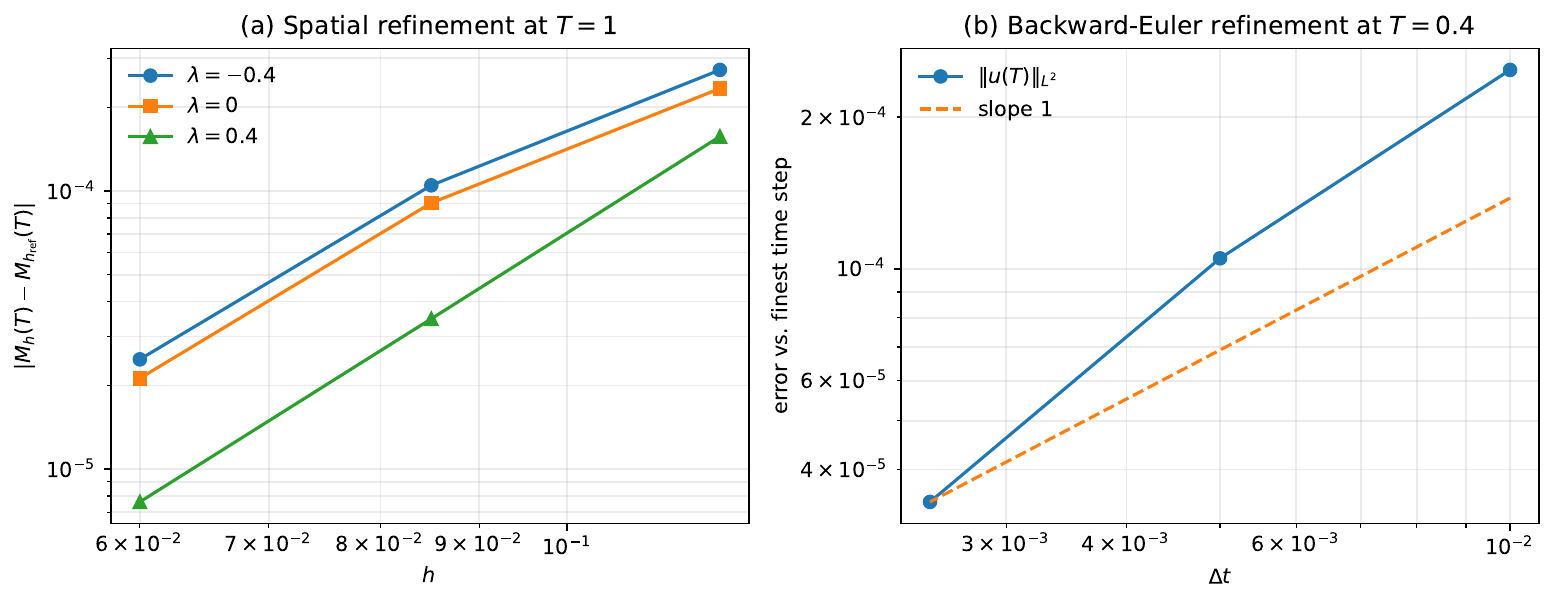}
\caption{Finite-element refinement checks. (a) Error in final 2D mass relative
to the finest mesh $h=0.045$ for $\lambda=-0.4,0,0.4$. (b) Temporal error in
$\|u(T)\|_{L^2}$ relative to $\Delta t=0.00125$, together with a slope-one
reference.}
\label{fig:fenicsx-convergence}
\end{figure}

The temporal study uses $h=0.055$, $T=0.4$ and
$\Delta t\in\{0.01,0.005,0.0025,0.00125\}$.  The centered observed rates for
$\|u(T)\|_{L^2}$ are $1.022$ and $1.028$, consistent with first-order
backward Euler behavior.  Figure~\ref{fig:fenicsx-convergence} summarizes the
spatial and temporal checks.  The spatial curves are plotted as differences
from the finest available mesh, so the figure is not interpreted as a theorem
on high-order convergence of integral output functionals.

In three dimensions, the refinement sequence
$h\in\{0.18,0.15,0.12,0.10\}$ at $\lambda=0$ gives
\[
M_{0.18}=0.26235322,\quad M_{0.15}=0.26159299,\quad
M_{0.12}=0.26132480,\quad M_{0.10}=0.26120925.
\]
The last refinement changes the mass by only $0.044\%$ and
$\|u(T)\|_{L^2}$ by approximately $0.111\%$, providing an independent check
that the 3D computation is also in a stable refinement regime.

\subsection*{Resolved spatial effect of the nonlinear boundary exchange}

Table~\ref{tab:lambda-effect} reports the transient solution at $T=1$ for
$\lambda\in\{-0.4,0,0.4\}$.  Negative $\lambda$ lowers both the total mass
and $L^2$ amplitude, whereas positive $\lambda$ increases them.  The same
ordering occurs in two and three dimensions.

\begin{table}[htbp]
\centering
\caption{Transient FEniCSx results at $T=1$ with $\Delta t=0.0025$.  The 2D
mesh uses $h=0.06$ and the 3D mesh uses $h=0.12$.  Percentages are measured
relative to the corresponding $\lambda=0$ solution.}
\label{tab:lambda-effect}
\begin{tabular}{ccrrrr}
\toprule
Dim. & $\lambda$ & $M(T)$ & $\Delta M$ & $\|u(T)\|_{L^2}$ & $\Delta\|u\|_{L^2}$ \\
\midrule
2D & $-0.4$ & 0.472897 & $-5.40\%$ & 0.298170 & $-4.06\%$ \\
2D & $0$    & 0.499904 & --           & 0.310788 & -- \\
2D & $0.4$  & 0.553734 & $+10.77\%$ & 0.334649 & $+7.68\%$ \\
\midrule
3D & $-0.4$ & 0.233545 & $-10.63\%$ & 0.159647 & $-9.08\%$ \\
3D & $0$    & 0.261325 & --           & 0.175591 & -- \\
3D & $0.4$  & 0.313307 & $+19.89\%$ & 0.206124 & $+17.39\%$ \\
\bottomrule
\end{tabular}
\end{table}

\begin{figure}[htbp]
\centering
\includegraphics[width=0.99\textwidth]{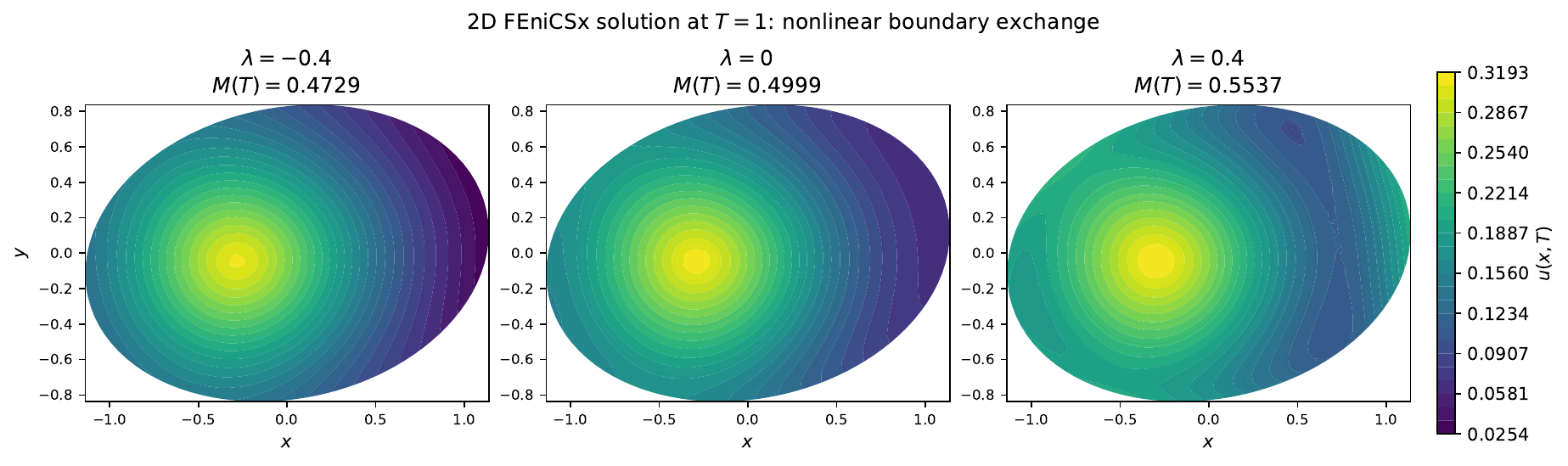}
\caption{Two-dimensional FEniCSx solution $u(x,T)$ at $T=1$ for
$\lambda=-0.4,0,0.4$, with $h=0.06$ and $\Delta t=0.0025$.  A common color
scale is used in all panels.  The corresponding masses are $0.4729$, $0.4999$
and $0.5537$.}
\label{fig:fenicsx-2d-field}
\end{figure}

Figure~\ref{fig:fenicsx-2d-field} displays the actual 2D finite-element field
at $T=1$.  The same scalar range is used in all three panels.  The positive
boundary source produces a visible near-interface enrichment on the activated
side of the ellipse, while the negative-flux case is depleted there.

\begin{figure}[htbp]
\centering
\includegraphics[width=1.00\textwidth,trim=0 0 0 52,clip]{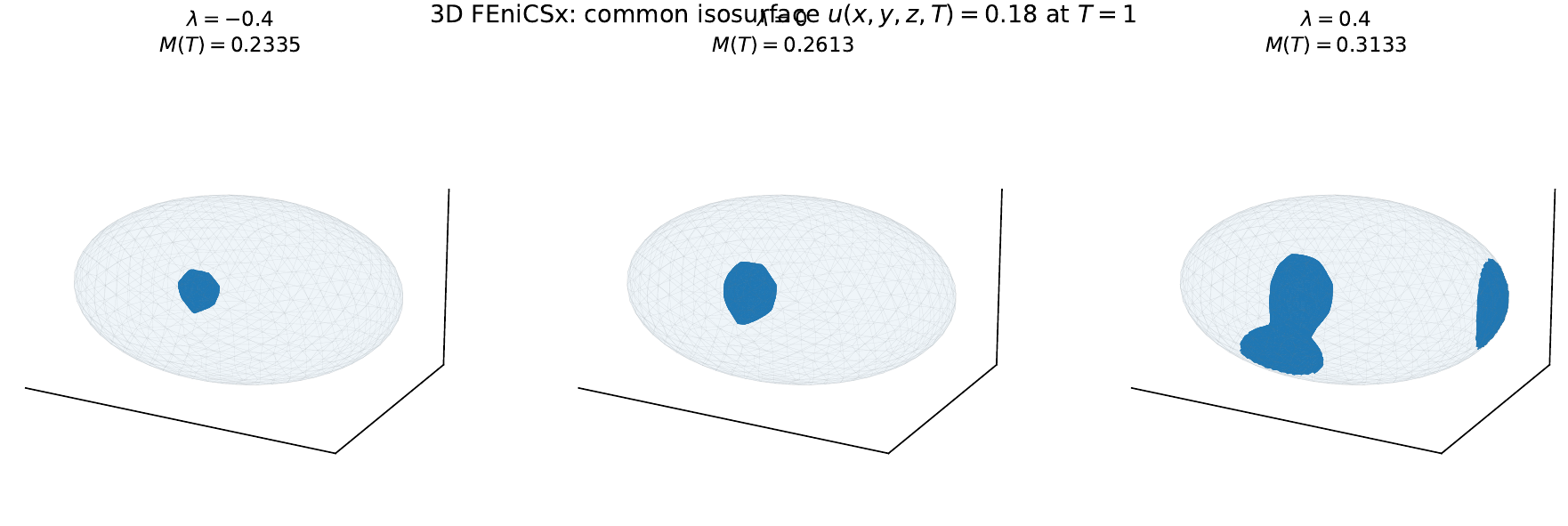}
\caption{Three-dimensional FEniCSx solutions at $T=1$, represented by the common isosurface $u(x,y,z,T)=0.18$. From left to right, $\lambda=-0.4,0,0.4$. The same isovalue, viewing angle and computational domain are used in all panels. The corresponding masses are $0.2335$, $0.2613$ and $0.3133$.}
\label{fig:fenicsx-3d-iso}
\end{figure}

The true volumetric calculation gives the complementary 3D picture in
Figure~\ref{fig:fenicsx-3d-iso}.  We use the same absolute isovalue $u=0.18$
in every panel.  As $\lambda$ increases, the high-density superlevel region
grows; for $\lambda=0.4$ a distinct component appears near the active
interface in addition to the central region.  This comparison uses the actual
3D field rather than an extrusion of the 2D computation.

\subsection*{Stationary continuation}

We also continue the positive stationary solution in $\lambda$ at
$\chi=0.35$.  Starting from the homogeneous equilibrium at $\lambda=0$, SNES
continuation converges throughout $[-0.4,0.4]$ and produces a smooth monotone
branch.  The stationary mass increases from $1.72293$ at $\lambda=-0.4$ to
$2.19531$ at $\lambda=0$ and $2.88164$ at $\lambda=0.4$; the corresponding
$L^2$ norm increases from $1.01294$ to $1.27586$ and $1.69064$.  Since
$\chi=0.35<\chi_c\approx0.60819$, this computation lies in the
invertibility region of Corollary~\ref{cor:chi-critical} and provides a direct
numerical counterpart of the local branch in
Theorem~\ref{thm:lambda-branch}.

\subsection*{Stationary mass sensitivity at zero exchange}\label{sec:mass-sensitivity}
We verify Proposition~\ref{prop:boundary-response} on the rotated ellipse
with semi-axes $(1.15,0.82)$ and rotation $12^\circ$. We take
$p=4$, $q=2$, $\chi=0.35$ and the model coefficients specified above.
In coordinates $(x',y')$ aligned with the axes of the ellipse, the
boundary weight is
\[
b(x,y)=0.10+0.90\exp\left(
-\left(\frac{x'-0.82(1.15)}{0.24}\right)^2
-\left(\frac{y'}{0.40}\right)^2\right).
\]
On each inscribed polygon $\Omega_h$ we solve the two nonlinear stationary
finite-element systems at $\lambda=\pm\eta$ in continuous piecewise affine
spaces using an independent implementation with NumPy and SciPy. Both
Newton solves start at the same positive homogeneous state. Volume
quadrature is exact for the polynomial integrands, and the boundary
integrals use a 12-point Gauss rule per edge. All computed nodal values
are positive. The largest assembled residual in the coefficient
$\ell^\infty$ norm is $1.60\times10^{-14}$.

Writing $M_h(\lambda)=\int_{\Omega_h}u_{h,\lambda}\,dx$, we compare
\[
 D_{h,\eta}=\frac{M_h(\eta)-M_h(-\eta)}{2\eta},
 \qquad
 S_h=\frac{u_*}{\mu u_*+\alpha u_*c_*/d_*}
     \int_{\partial\Omega_h}b\,dS .
\]
Here $S_h$ follows from testing the linearized discrete equations with
constants, using the same boundary quadrature as in the nonlinear solves.
A separate solve of the discrete linearized system gives the same mass
derivative within $10^{-10}$ in absolute value. On the smooth ellipse,
the formula gives $S=1.4792081431$ by quadrature of the exact
parametrization. The comparison with $S_h$ measures the centered
difference error at fixed $h$. The comparison with $S$ also includes the
effect of replacing the curved boundary by line segments.

\begin{table}[htbp]
\centering
\caption{Stationary mass derivative under mesh refinement at
$\eta=3.125\times10^{-4}$. The last column gives the relative error
with respect to the smooth ellipse.}
\label{tab:mass-sensitivity-mesh}
\begin{tabular}{rrrrrr}
\toprule
Target size & Maximum edge & Vertices & $S_h$ & $D_{h,\eta}$ & $|D_{h,\eta}-S|/S$ \\
\midrule
0.16 & 0.3162 & 133 & 1.483907965 & 1.483907863 & $3.18\times10^{-3}$ \\
0.08 & 0.1432 & 497 & 1.480410635 & 1.480410660 & $8.13\times10^{-4}$ \\
0.04 & 0.0766 & 1911 & 1.479512196 & 1.479512235 & $2.06\times10^{-4}$ \\
0.02 & 0.0377 & 7522 & 1.479284162 & 1.479284204 & $5.14\times10^{-5}$ \\
\bottomrule
\end{tabular}
\end{table}

\begin{table}[htbp]
\centering
\caption{Step refinement on the finest mesh. The last column gives
the observed order upon halving $\eta$.}
\label{tab:mass-sensitivity-step}
\begin{tabular}{rrrr}
\toprule
$\eta$ & $D_{h,\eta}$ & $|D_{h,\eta}-S_h|/S_h$ & Order \\
\midrule
0.0025 & 1.4792862282 & $1.40\times10^{-6}$ & -- \\
0.00125 & 1.4792847762 & $4.15\times10^{-7}$ & 1.75 \\
0.000625 & 1.4792843227 & $1.08\times10^{-7}$ & 1.94 \\
0.0003125 & 1.4792842037 & $2.79\times10^{-8}$ & 1.96 \\
\bottomrule
\end{tabular}
\end{table}

Table~\ref{tab:mass-sensitivity-mesh} shows that the discrepancy with
the smooth-ellipse formula decreases over the four meshes.
Table~\ref{tab:mass-sensitivity-step} shows the approach to second
order for small $\eta$ on the finest mesh. At the smallest step,
the relative error with respect to $S_h$ is $2.79\times10^{-8}$ and the
error with respect to $S$ is $5.14\times10^{-5}$. The relative difference
between $S_h$ and $S$ is $5.14\times10^{-5}$ on this mesh.

\par\medskip\noindent\textbf{Finite-element residual and mass-balance identity.}\quad 
Let $V_h$ denote the continuous piecewise affine space on a boundary-fitted simplicial mesh. With $u_h^{n+1},v_h^{n+1}\in V_h$, backward Euler requires
\begin{align}
\left(\frac{u_h^{n+1}-u_h^n}{\Delta t},\varphi_h\right)
&+\big((|\nabla u_h^{n+1}|^{p-2}+\delta)\nabla u_h^{n+1},\nabla\varphi_h\big)
-\chi(u_h^{n+1}\nabla v_h^{n+1},\nabla\varphi_h)\\
&=(\mu u_h^{n+1}(1-u_h^{n+1})-\alpha u_h^{n+1}v_h^{n+1},\varphi_h)
+\lambda\langle b(u_h^{n+1})^{q-1},\varphi_h\rangle_{\partial\Omega},
\end{align}
and
\[
\left(\frac{v_h^{n+1}-v_h^n}{\Delta t},\psi_h\right)+\varepsilon(\nabla v_h^{n+1},\nabla\psi_h)
=((-u_h^{n+1}v_h^{n+1}+\sigma u_h^{n+1}-\beta v_h^{n+1}),\psi_h).
\]
Testing with $\varphi_h=1$ gives the discrete mass identity exactly up to algebraic, quadrature and nonlinear-solver errors. It is therefore an implementation diagnostic, not an independent proof of convergence.

\section{Three-dimensional refinement at $p=5$}\label{sec:numerics-supplement}

\subsection{Model, discretization, and computational protocol}\label{subsec:jde-protocol}
We investigate the three-dimensional coupled parabolic system
\begin{align}
\partial_t u-\nabla\!\cdot\!\bigl[(|\nabla u|^{p-2}+\delta)\nabla u\bigr]
 +\chi\nabla\!\cdot(u\nabla v)&=\mu u(1-u)-\alpha uv
 &&\text{in }\Omega\times(0,T),\label{eq:jde-u}\\
\partial_t v-\varepsilon\Delta v&=-uv+\sigma u-\beta v
 &&\text{in }\Omega\times(0,T),\label{eq:jde-v}
\end{align}
with boundary conditions
\begin{equation}\label{eq:jde-bc}
\bigl[(|\nabla u|^{p-2}+\delta)\nabla u-\chi u\nabla v\bigr]\cdot\nu
=\lambda b(x)u^{q-1},\qquad \partial_\nu v=0\quad\text{on }\partial\Omega\times(0,T).
\end{equation}
The computations use conforming piecewise affine finite elements on tetrahedral meshes and a time-stepping nonlinear solver implemented in FEniCSx. The fully implicit scheme uses the coefficients of \eqref{eq:num-parameters} with the exponent changed to $p=5$. In the diffusion coefficient the implementation adds $10^{-24}$ to the squared gradient. The supplementary file \texttt{model\_forms.py} gives the initial Gaussian profiles and the boundary weight in rotated coordinates. The reported tests use \(p=5\), \(q=2\), \(\chi=0.35\), \(\lambda=0.4\), and final time \(T=0.2\). Spatial refinement is performed with \(\Delta t=0.005\); temporal refinement is performed with nominal mesh parameter \(h=0.10\).

The domain is approximated by a family of tetrahedral polyhedra \(\Omega_h\). Their volumes differ with refinement; thus comparisons of solutions defined on different meshes require both spatial localization and a clear specification of the integration region. In the spatial studies below, the fine-grid solution at \(h_{\rm ref}=0.05\) is a \emph{numerical reference}, not an exact solution. The reference mesh contains 16,561 vertices and 89,187 tetrahedra, and its computed volume is approximately 2.445668. The mesh sizes and solver diagnostics are collected in Table~\ref{tab:jde-mesh}.

\begin{table}[htbp]\centering\caption{Three-dimensional mesh refinement and selected solver diagnostics at \(T=0.2\). The reported minimum is the smallest nodal value of \(u_h\) observed over the saved time levels. The relative mass-balance residual is defined in Section~\ref{subsec:jde-balance}.}\label{tab:jde-mesh}
\begin{tabular}{@{}rrrrrr@{}}\toprule
\(h\)&Vertices&Tetrahedra&\(|\Omega_h|\)&\(\min u_h\)&Max. relative balance residual\\\midrule
0.200&452&1,644&2.401863&-0.005087&\(1.558\times10^{-8}\)\\
0.150&859&3,567&2.419451&0.003916&\(3.028\times10^{-9}\)\\
0.100&2,521&11,832&2.436228&0.014548&\(2.784\times10^{-10}\)\\
0.075&5,350&26,891&2.441487&0.020881&\(4.717\times10^{-11}\)\\
0.050&16,561&89,187&2.445668&0.024877&\(1.780\times10^{-11}\)\\\bottomrule
\end{tabular}\end{table}

\subsection{Spatial $L^2$ refinement}\label{subsec:jde-spatial}
Let \(w\in\{u,v\}\). We compare \(w_h(T)\) with the fine-mesh reference \(w_{\rm ref}(T)\) using tetrahedral quadrature on the reference mesh and piecewise affine interpolation of the coarse-mesh solution at quadrature points belonging to \(\Omega_h\). The resulting measured quantity is
\begin{equation}\label{eq:jde-L2}
E_{h,0}^{w}=\left(\sum_{K\in\mathcal T_{\rm ref}}\sum_{a:\,x_{K,a}\in\Omega_h}
\omega_{K,a}|w_h(x_{K,a},T)-w_{\rm ref}(x_{K,a},T)|^2\right)^{1/2}.
\end{equation}
The quadrature coverage, defined as the retained quadrature weight divided by the total reference weight, is 99.35239\%, 99.98192\%, 100.00000\%, and 100.00000\% for \(h=0.20,0.15,0.10,0.075\), respectively. A reported 100\% means all \emph{sampled quadrature points} were located; it is not a proof of exact geometric coincidence. The values in Table~\ref{tab:jde-spatial} are therefore discrete differences on the sampled overlap, not exact full-domain errors.

\begin{figure}[htbp]
\centering
\includegraphics[width=0.82\linewidth]{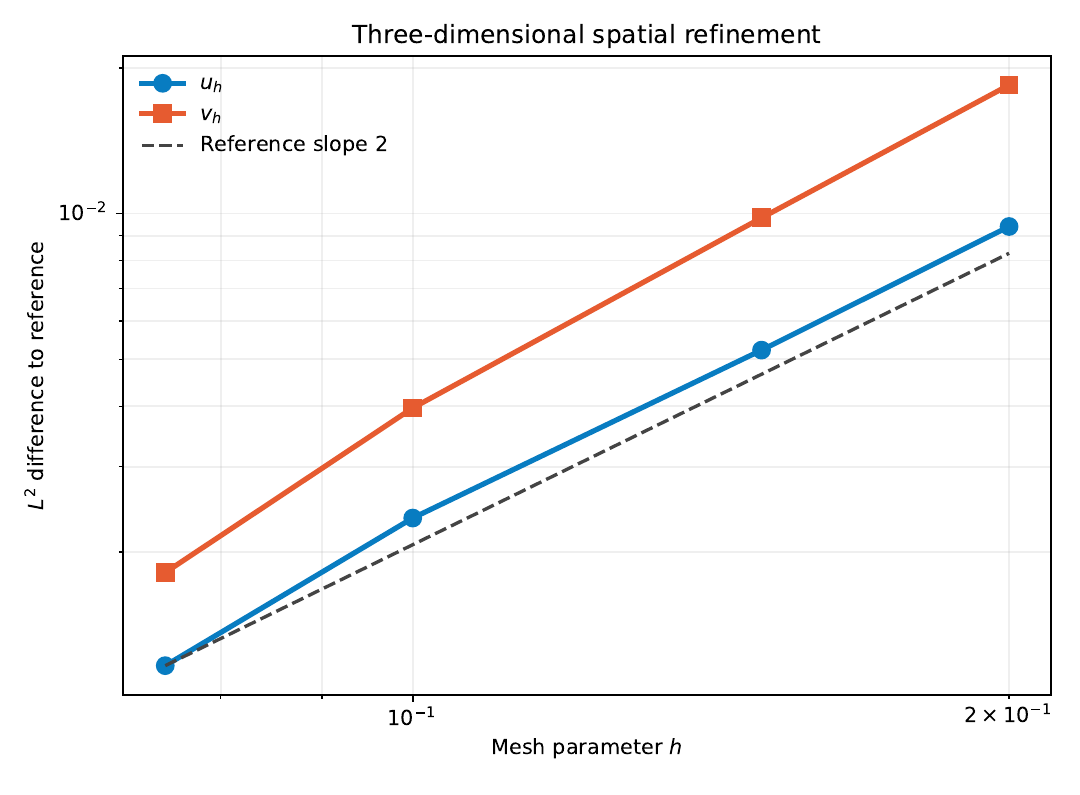}
\caption{Spatial \(L^2\)-differences for \(u_h\) and \(v_h\) relative to the \(h=0.05\) reference. The slope-two line is a reference for the observed refinement slopes.}
\label{fig:jde-L2}
\end{figure}

\begin{table}[htbp]\centering\caption{Spatial \(L^2\)-differences to the \(h_{\rm ref}=0.05\) numerical reference at \(T=0.2\), with fixed \(\Delta t=0.005\). Apparent rates are computed between consecutive rows.}\label{tab:jde-spatial}
\begin{tabular}{@{}rrrrr@{}}\toprule
\(h\)&\(E_{h,0}^{u}\)&Rate \(u\)&\(E_{h,0}^{v}\)&Rate \(v\)\\\midrule
0.200&\(9.404904\times10^{-3}\)&--&\(1.843516\times10^{-2}\)&--\\
0.150&\(5.223715\times10^{-3}\)&2.0440&\(9.800780\times10^{-3}\)&2.1962\\
0.100&\(2.349846\times10^{-3}\)&1.9702&\(3.966936\times10^{-3}\)&2.2307\\
0.075&\(1.164407\times10^{-3}\)&2.4407&\(1.813071\times10^{-3}\)&2.7217\\\bottomrule
\end{tabular}\end{table}
The differences decrease consistently under refinement, with apparent rates predominantly near two. Because the reference has finite spatial resolution, the time step is fixed, and the geometry changes with \(h\), these observations do not by themselves establish a second-order error estimate for the nonlinear system.
The slopes of the $u$ and $v$ curves can be compared in Figure~\ref{fig:jde-L2}.

\begin{figure}[htbp]
\centering
\includegraphics[width=0.82\linewidth]{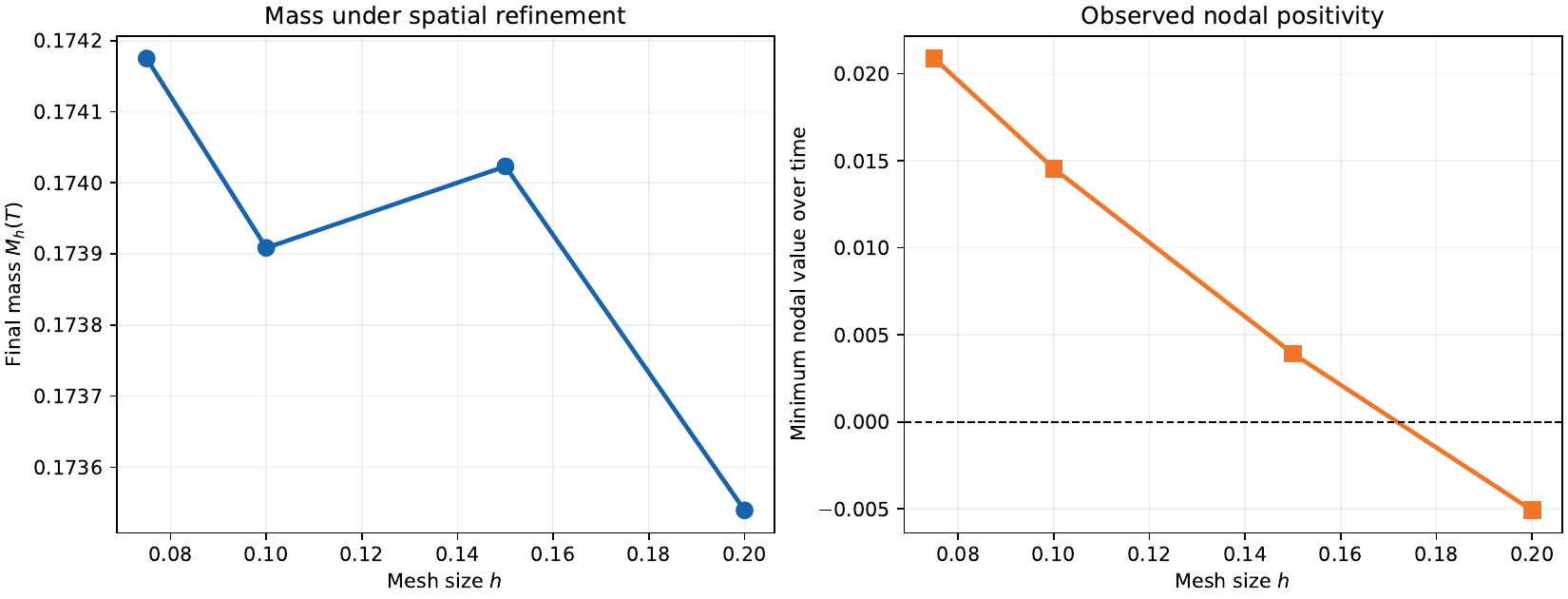}
\caption{Three-dimensional mesh refinement used in the numerical experiments.}
\label{fig:jde-refinement}
\end{figure}

The mesh sequence is illustrated in Figure~\ref{fig:jde-refinement}.

\subsection{Temporal refinement}\label{subsec:jde-temporal}
At fixed \(h=0.10\), the solutions at \(\Delta t=0.01,0.005,0.0025\) are compared with the numerical reference at \(\Delta t_{\rm ref}=0.00125\), all at \(T=0.2\). The stored tetrahedral meshes were checked to have matching coordinates and connectivity. Hence the squared \(L^2\)-difference of two \(P_1\) functions can be integrated exactly elementwise: for nodal differences \(d_1,\ldots,d_4\) on a tetrahedron \(K\),
\begin{equation}\label{eq:jde-massmatrix}
\int_K\!\left(\sum_{i=1}^4d_i\varphi_i\right)^2\!dx
=\frac{|K|}{20}\left[\left(\sum_{i=1}^4d_i\right)^2+\sum_{i=1}^4d_i^2\right].
\end{equation}
The time-step comparisons are summarized in Table~\ref{tab:jde-temporal}.

\begin{figure}[htbp]
\centering
\includegraphics[width=0.82\linewidth]{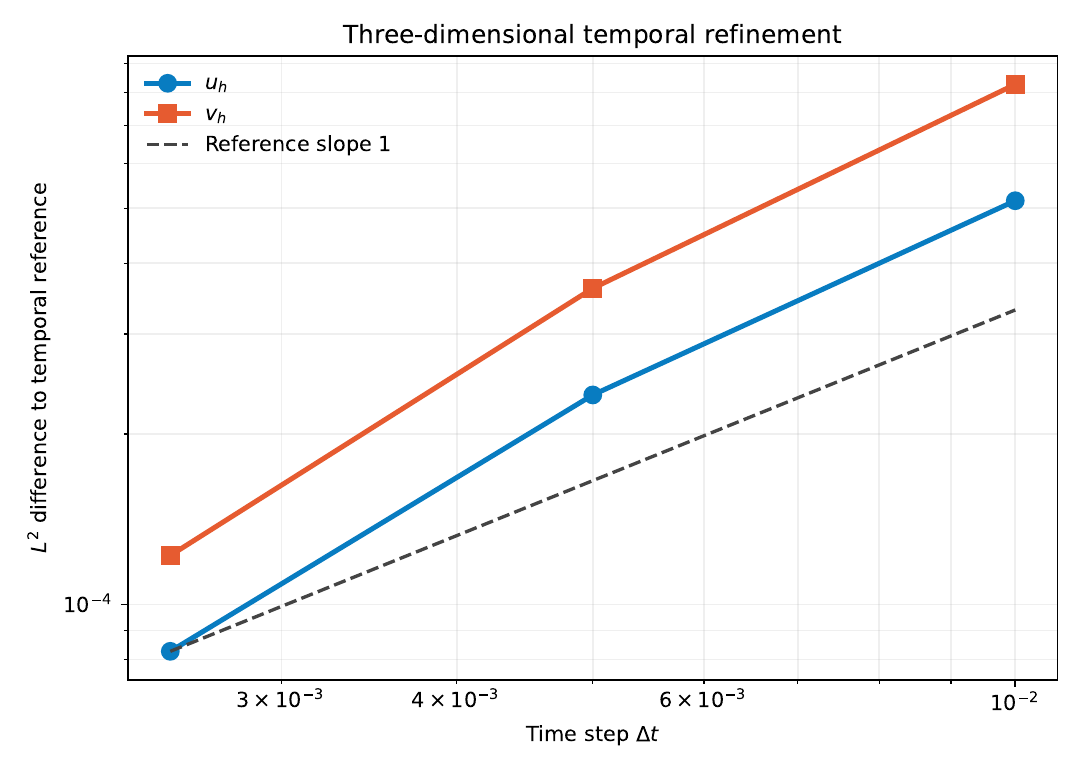}
\caption{Temporal \(L^2\)-differences on the fixed tetrahedral mesh. The slope-one line is shown for orientation.}
\label{fig:jde-temporal}
\end{figure}

\begin{table}[htbp]\centering\caption{Temporal \(L^2\)-differences at \(T=0.2\) on the fixed \(h=0.10\) mesh, relative to \(\Delta t_{\rm ref}=0.00125\).}\label{tab:jde-temporal}
\begin{tabular}{@{}rrrrr@{}}\toprule
\(\Delta t\)&\(E_{\Delta t}^{u}\)&Rate \(u\)&\(E_{\Delta t}^{v}\)&Rate \(v\)\\\midrule
0.0100&\(5.155573\times10^{-4}\)&--&\(8.270763\times10^{-4}\)&--\\
0.0050&\(2.342794\times10^{-4}\)&1.1379&\(3.612260\times10^{-4}\)&1.1951\\
0.0025&\(8.270764\times10^{-5}\)&1.5021&\(1.220705\times10^{-4}\)&1.5652\\\bottomrule
\end{tabular}\end{table}
Both components display a systematic reduction in temporal differences. Rates exceeding one should not be interpreted as temporal superconvergence: for a first-order leading error \(C\Delta t\), subtraction of a nonzero reference error produces a difference proportional to \(|\Delta t-\Delta t_{\rm ref}|\), which can yield apparent rates above one. A reference-independent estimate would require additional successive-step comparisons or a finer reference.
The finite-reference time-step differences are plotted in Figure~\ref{fig:jde-temporal}.

\subsection{Gradient refinement and nonlinear energy distance}\label{subsec:jde-grad}
Since the principal diffusion is nonlinear, we also compare piecewise constant element gradients. At quadrature points \(x_{K,a}\) of the fine mesh lying in the coarse domain, we evaluate the gradients of the containing coarse and reference tetrahedra. We report the sampled-overlap seminorm differences \(E_{h,\nabla}^{u}\) and \(E_{h,\nabla}^{v}\) and the nonlinear energy distance
\begin{equation}\label{eq:jde-energy}
E_{h,p}^{u}=\left(\sum_{K,a:\,x_{K,a}\in\Omega_h}\omega_{K,a}
\big|F(\nabla u_h(x_{K,a}))-F(\nabla u_{\rm ref}(x_{K,a}))\big|^2\right)^{1/2},
\qquad F(\xi)=|\xi|^{(p-2)/2}\xi.
\end{equation}
The transformation \(F\) is natural for monotone \(p\)-growth diffusion, since for \(p\ge2\) the monotonicity product
\((|\xi|^{p-2}\xi-|\eta|^{p-2}\eta)\cdot(\xi-\eta)\)
is comparable to \(|F(\xi)-F(\eta)|^2\), with constants depending on \(p\). If \(\delta>0\), the linear regularizing contribution \(\delta|\nabla u_h-\nabla u_{\rm ref}|^2\) is not included in the reported nonlinear energy distance.
The results are collected in Table~\ref{tab:jde-gradient}.

\begin{figure}[htbp]
\centering
\includegraphics[width=0.82\linewidth]{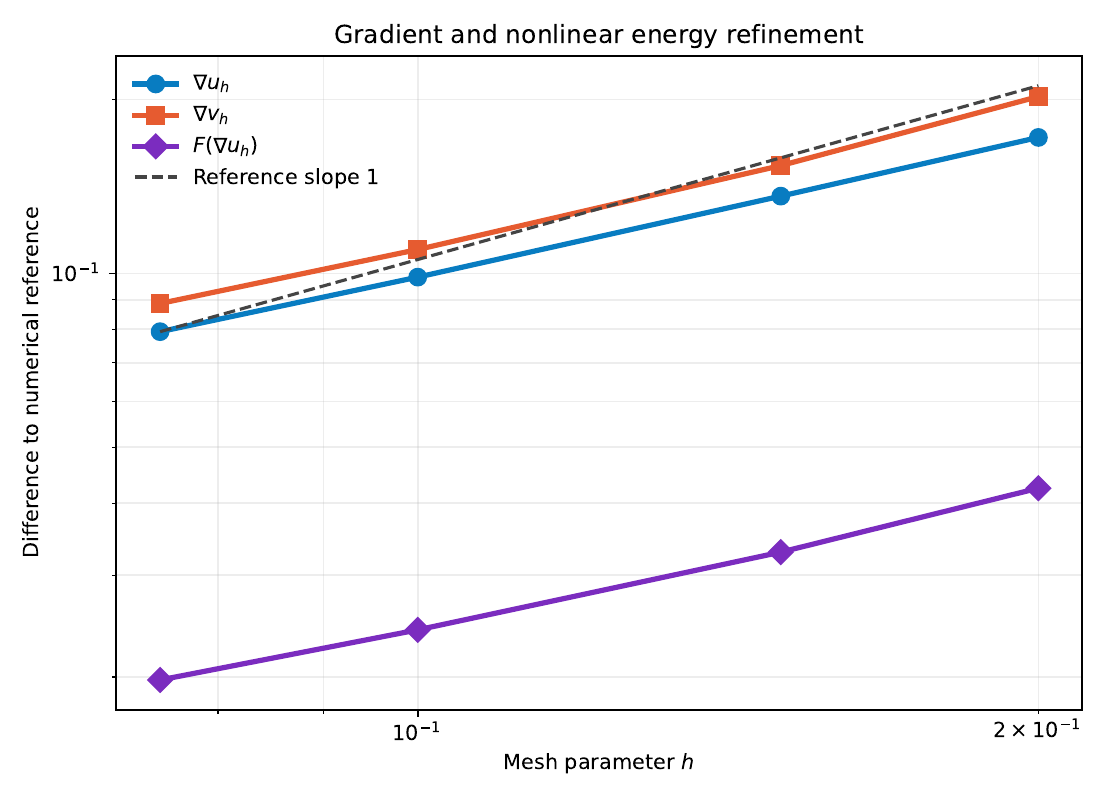}
\caption{Refinement of the gradient differences for \(u_h\), \(v_h\), and the nonlinear energy distance associated with \(F(\nabla u_h)\).}
\label{fig:jde-gradient}
\end{figure}

\begin{table}[htbp]\centering\caption{Three-dimensional gradient and nonlinear-energy differences relative to \(h_{\rm ref}=0.05\), with fixed \(\Delta t=0.005\). The coverage percentages refer to sampled reference quadrature weight.}\label{tab:jde-gradient}
\begin{tabular}{@{}rrrrr@{}}\toprule
\(h\)&\(E_{h,\nabla}^{u}\)&\(E_{h,\nabla}^{v}\)&\(E_{h,p}^{u}\)&Coverage (\%)\\\midrule
0.200&0.17195141&0.20236801&0.04245508&99.35239\\
0.150&0.13606153&0.15369256&0.03289930&99.98192\\
0.100&0.09850340&0.10996094&0.02412924&100.00000\\
0.075&0.07925095&0.08868052&0.01976019&100.00000\\\bottomrule
\end{tabular}\end{table}
All three quantities decrease with refinement. Their observed rates are below one and should be treated as finite-reference indicators rather than claims of a sharp \(H^1\) or natural-distance convergence order. The discrete geometry and the sampling coverage are additional sources of uncertainty.
The gradient and nonlinear-energy differences are compared in Figure~\ref{fig:jde-gradient}.

\subsection{Discrete mass balance and nodal sign diagnostics}\label{subsec:jde-balance}
Integration of the first equation over the domain and use of the prescribed total flux give the formal mass identity
\begin{equation}\label{eq:jde-mass}
\frac{d}{dt}\int_\Omega u\,dx
=\int_\Omega\bigl[\mu u(1-u)-\alpha uv\bigr]dx
+\lambda\int_{\partial\Omega}b(x)u^{q-1}\,ds.
\end{equation}
The solver's recorded relative mass-balance residual decreases from \(1.558\times10^{-8}\) at \(h=0.20\) to \(1.780\times10^{-11}\) at \(h=0.05\); on the finest mesh the recorded maximum absolute residual is \(1.803\times10^{-12}\). Writing $D$ for the backward mass difference per unit time, $R$ for the integrated reaction and $B$ for the boundary input, the reported relative residual is $|D-R-B|/\max(|D|,|R|,|B|,10^{-14})$. The finest-grid final mass is approximately 0.17437614. The nonlinear solver required at most eight SNES iterations in the reported refinement runs.

The minimum recorded nodal value of \(u_h\) was negative on the coarsest mesh (approximately \(-5.087\times10^{-3}\), with six time levels containing negative nodal values), but nonnegative on all four finer meshes. On the finest mesh, the minimum recorded nodal values over time were approximately 0.0248774 for \(u_h\) and 0.0883294 for \(v_h\). At \(T=0.2\), the fine-grid nodal ranges were \([0.0329442,0.279885]\) for \(u_h\) and \([0.0883322,0.405027]\) for \(v_h\). These are observations about the computed nodal values; they do not constitute a discrete positivity theorem.

\subsection{Effect of the nonlinear boundary-flux coefficient}\label{subsec:jde-lambda}
To assess the boundary mechanism, we vary \(\lambda\in\{-0.4,0,0.4\}\) while holding \(h=0.10\), \(\Delta t=0.005\), \(T=0.2\), and the other parameters fixed. All three runs use 2,521 vertices and 11,832 tetrahedra.
The results are collected in Table~\ref{tab:jde-lambda}.

\begin{table}[htbp]\centering\caption{Dependence of the final total \(u\)-mass and the minimum nodal \(u_h\) observed over time on the nonlinear boundary-flux coefficient.}\label{tab:jde-lambda}
\begin{tabular}{@{}rrr@{}}\toprule
\(\lambda\)&Final \(\int_{\Omega_h}u_h\,dx\)&Minimum recorded \(u_h\)\\\midrule
-0.4&0.166907805&0.01377527\\
0&0.169871106&0.01415428\\
0.4&0.173908542&0.01454773\\\bottomrule
\end{tabular}\end{table}
The final total mass increases across these three tested values of \(\lambda\). This does not imply a pointwise comparison principle. Indeed, at \(T=0.2\), the nodal difference \(u_{\lambda=-0.4}-u_{\lambda=0}\) ranges approximately from \(-0.0145783\) to \(0.0005204\), while \(u_{\lambda=0.4}-u_{\lambda=0}\) ranges from \(-0.0012464\) to \(0.0352353\); each difference changes sign across the mesh.

\subsection{Three-dimensional visualization}\label{subsec:jde-visual}
\begin{figure}[htbp]
\centering
\includegraphics[width=0.82\linewidth]{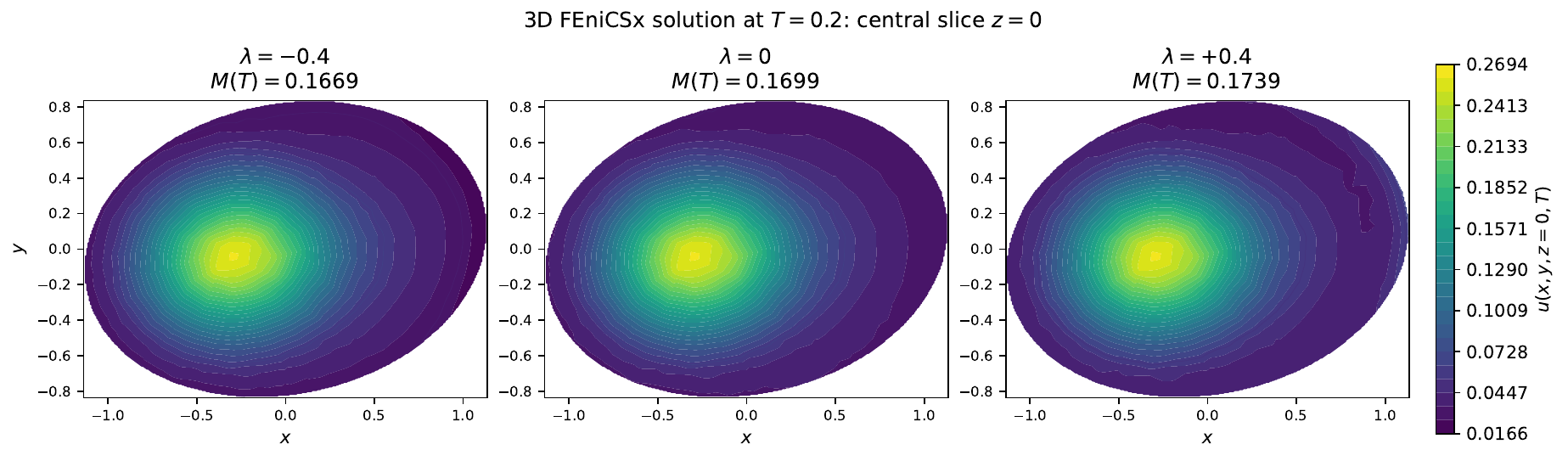}
\caption{Density $u_h$ on the central plane $z=0$ at $T=0.2$ for $h=0.10$.}
\label{fig:jde-slice}
\end{figure}

\begin{figure}[htbp]
\centering
\includegraphics[width=0.82\linewidth]{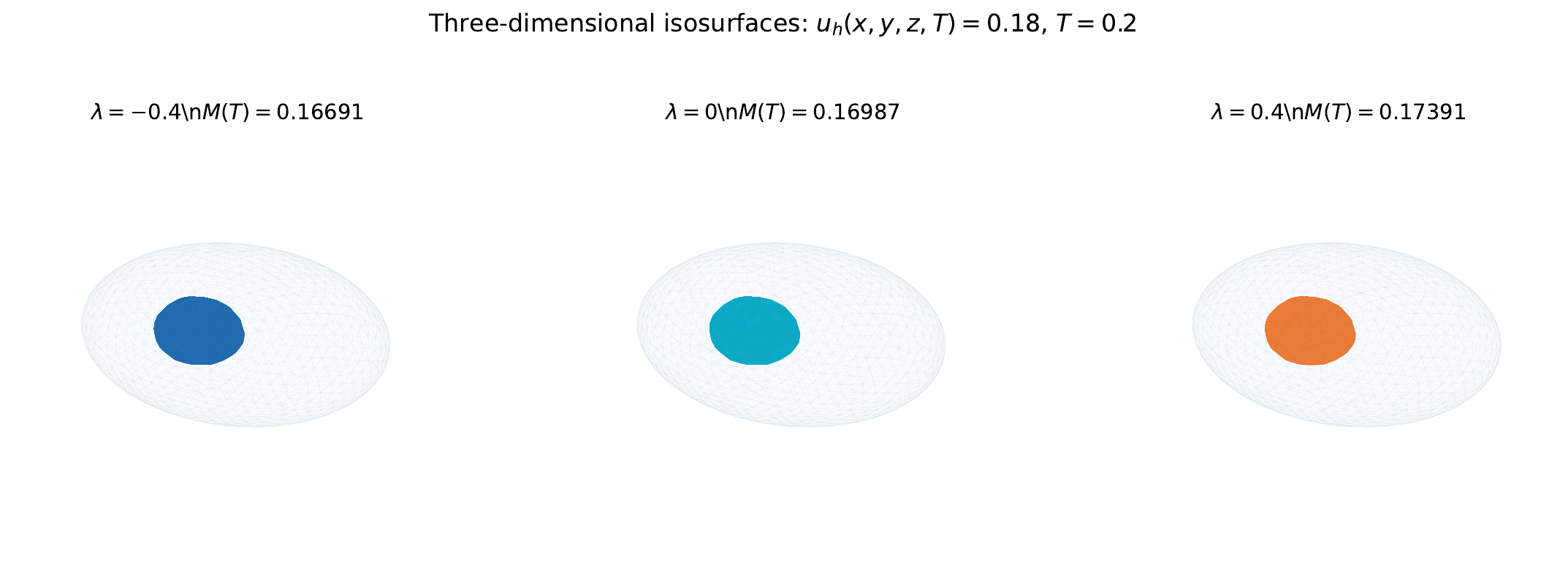}
\caption{Level surface $u_h=0.18$ at $T=0.2$ on the $h=0.10$ mesh.}
\label{fig:jde-isosurfaces}
\end{figure}

\begin{figure}[htbp]
\centering
\includegraphics[width=0.82\linewidth]{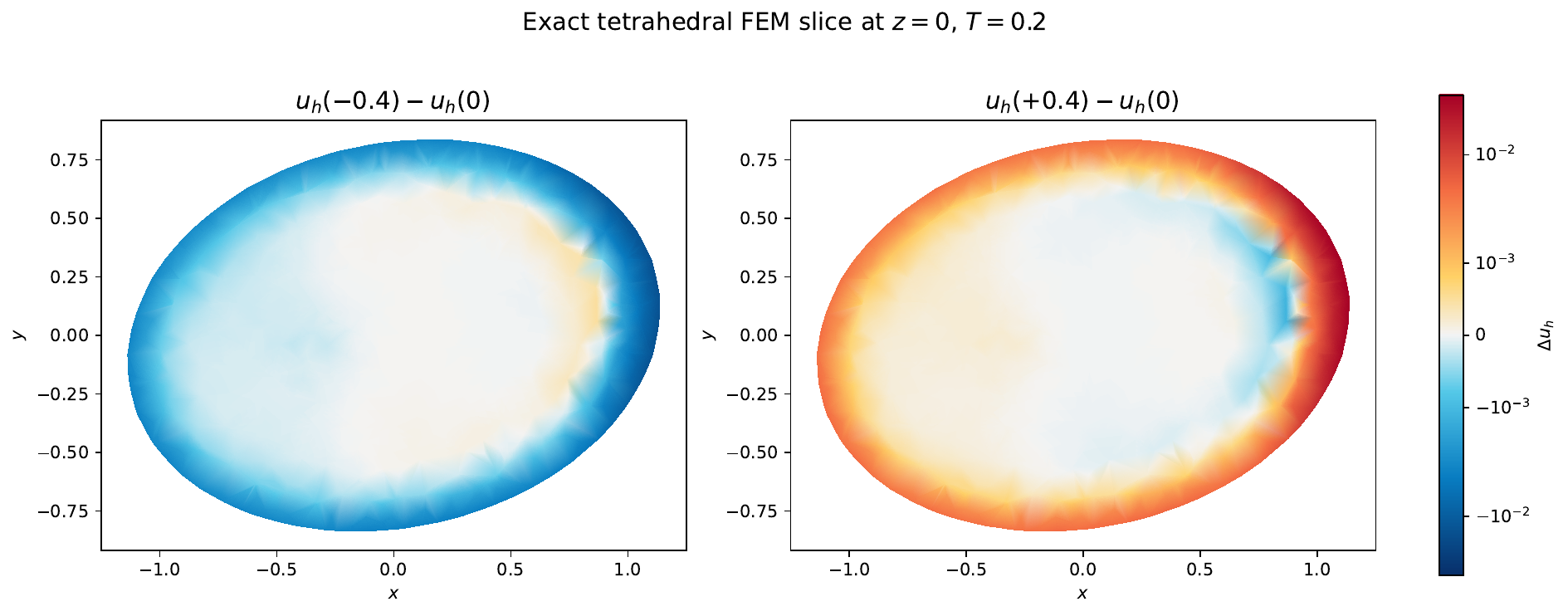}
\caption{Density difference relative to zero boundary exchange on the plane $z=0$ at $T=0.2$, for $\lambda=-0.4$ (left) and $0.4$ (right).}
\label{fig:jde-field-difference}
\end{figure}

Figures~\ref{fig:jde-slice}--\ref{fig:jde-field-difference} compare the three boundary-flux coefficients at a common final time.
The common level $u_h=0.18$ is shown in Figure~\ref{fig:jde-isosurfaces}.


\subsection{Summary and limitations}\label{subsec:jde-summary}
The experiments show consistent decreases in the measured spatial \(L^2\), temporal \(L^2\), gradient, and nonlinear-energy differences as the discretizations are refined. The discrete mass-balance diagnostics are small, and the tested boundary-flux coefficients have a clear effect on the total mass. Several qualifications are essential: (i) all reported refinement differences use finite-resolution numerical references; (ii) the spatial meshes approximate slightly different polyhedral domains; (iii) quadrature coverage measures sampled overlap, not exact intersection; (iv) temporal rates are biased by the nonzero reference step; and (v) observed nodal nonnegativity on selected meshes is not a proof of positivity preservation. Accordingly, the results support numerical consistency and reproducibility of the implementation without asserting unproved sharp rates or discrete maximum principles.

\section{Conclusion}

\label{sec:conclusion}

The homogeneous equilibrium loses modal stability when the taxis strength reaches the minimum threshold over the positive Neumann spectrum. A simple, nonresonant mode gives a local nonconstant branch. On the ellipse, the computed branches depart on either side of zero modal amplitude, and every sampled state has negative spectral abscissa on its own mesh. Continuum stability along the branch remains open.

Boundary exchange changes the stationary mass away from these crossings. Centered differences of stationary finite-element solutions agree with the predicted mass derivative on the ellipse. The transient ellipsoid calculations show that the total mass can increase while the pointwise response changes sign. In the positive-source regime the coupled mass and energy bounds leave a further analytical question: whether a single nonnegative approximation sequence realizes all the compactness and energy hypotheses for global weak solvability.

\section*{Data and code availability}
The arXiv ancillary files include the independent solver and the full numerical table for the stationary mass-sensitivity experiment in Section~\ref{sec:mass-sensitivity}. The full numerical supplement is available from the author. It contains solver and postprocessing scripts, stationary fields, branch and spectral tables, and the data and script used to produce Figure~\ref{fig:r23-signed}. Regeneration of the transient fields requires running the transient solver.

\section*{CRediT authorship contribution statement}
\textbf{Marcial Nguemfouo:} Conceptualization, Methodology, Formal analysis, Software, Validation, Visualization, Writing -- original draft, Writing -- review \& editing.

\section*{Funding}
This research received no specific grant from any funding agency in the public, commercial, or not-for-profit sectors.
\section*{Declaration of competing interest}
The author declares no competing interests.
\section*{Declaration of generative AI and AI-assisted technologies in the writing process}
During the preparation of this work the author used OpenAI ChatGPT in order to obtain editorial assistance, manuscript organization, figure preparation, and assistance with the implementation and documentation of the stationary mass-sensitivity experiment. After using this tool, the author reviewed and edited the content as needed and takes full responsibility for the content of the published article.

\end{document}